\documentclass[12pt,a4paper]{amsart}
\usepackage{color}
\usepackage{lmodern}
\usepackage{amsmath}
\usepackage{amssymb}
\usepackage{mathrsfs}
\usepackage{enumitem}
\usepackage{enumitem}
\usepackage[T1]{fontenc}

\usepackage[hmargin=1.1in]{geometry}

\newtheorem{theorem}{Theorem}[section]
\newtheorem{claim}[theorem]{Claim}

\newtheorem{lemma}[theorem]{Lemma}

\newtheorem{observation}[theorem]{Observation}
\newtheorem{corollary}[theorem]{Corollary}

\theoremstyle{definition}
\newtheorem{definition}[theorem]{Definition}
\newtheorem{example}[theorem]{Example}

\newtheorem{problem}[theorem]{Problem}

\newtheorem{discussion}[theorem]{Discussion}

\theoremstyle{remark}
\newtheorem{remark}[theorem]{Remark}

\newtheorem{notation}[theorem]{Notation}

\newcommand{\TV}{{\rm TV}}
\newcommand{\LFP}{{\rm LFP}}
\newcommand{\tp}{{\rm tp}}

\newcommand{\pth}{{\rm pth}}

\newcommand{\rth}{{\rm rth}}
\newcommand{\qth}{{\rm qth}}

\newcommand{\ind}{{\rm ind}}

\newcommand{\Prob}{{\rm Prob}}

\newcommand{\dg}{{\rm dg}}

\newcommand{\Rang}{{\rm Rang}}

\newcommand{\rest}{{\restriction}}

\newcommand{\then}{{\underline{then}}}

\newcommand{\Iff}{{\underline{iff}}}
\newcommand{\mn}{{\medskip\noindent}}
\newcommand{\sn}{{\smallskip\noindent}}

\newcommand{\cL}{{\mathscr L}}

\newcommand{\bbL}{{\mathbb L}}
\newcommand{\bbN}{{\mathbb N}}

\newcommand{\bbQ}{{\mathbb Q}}
\newcommand{\bbR}{{\mathbb R}}
\newcommand{\bbZ}{{\mathbb Z}}

\newcount\skewfactor
\def\mathunderaccent#1#2 {\let\theaccent#1\skewfactor#2
\mathpalette\putaccentunder}
\def\putaccentunder#1#2{\oalign{$#1#2$\crcr\hidewidth
\vbox to.2ex{\hbox{$#1\skew\skewfactor\theaccent{}$}\vss}\hidewidth}}

\newenvironment{PROOF}[2][\proofname.]
   {\begin{proof}[#1]\renewcommand{\qedsymbol}{\textsquare$_{\rm #2}$}}
   {\end{proof}}

\usepackage{hyperref}

\begin{document}

\title[Path Logics and the 0-1 Law I]{Path Logics and the $0$--$1$ Law I}

\author[M. Golshani ]{Mohammad Golshani }

\address{School of Mathematics, Institute for Research in Fundamental Sciences (IPM), P.O. Box:
19395-5746, Tehran, Iran.}

\email{golshani.m@gmail.com}

\urladdr{https://math.ipm.ac.ir/~golshani/}

\author[M. Mirabi]{Mostafa Mirabi}

\address{The Taft School,
Watertown, CT 06795, USA, and Wesleyan University, Middletown, CT 06459, USA }

\email{mmirabi@wesleyan.edu}
\urladdr{https://sites.google.com/site/mostafamirabi/}

\author[S. Shelah]{Saharon Shelah}
\address{Einstein Institute of Mathematics\\
Edmond J. Safra Campus, Givat Ram\\
The Hebrew University of Jerusalem\\
Jerusalem, 9190401, Israel\\
 and \\
 Department of Mathematics\\
 Hill Center - Busch Campus \\
 Rutgers, The State University of New Jersey \\
 110 Frelinghuysen Road \\
 Piscataway, NJ 08854-8019 USA}
\email{shelah@math.huji.ac.il}
\urladdr{http://shelah.logic.at}
\thanks{The first author's research has been supported by a grant from IPM (No. 1405030417).
The third author's research was partially supported by ISF 2320/23: The Israel Science Foundation (ISF) (2023-2027). This is publication 1096 of the third author.
}





\begin{abstract}
We study extensions of first-order logic by a path quantifier
$Q^{\pth}_k$. Two formulas specify the steps of a walk on $k$-tuples,
with the first taking priority whenever it allows a step. The
quantifier says that there is a unique shortest admissible walk between
the given endpoints. On finite structures, every $\bbL(Q^{\pth}_k)$-formula
is equivalent to a formula of least fixed-point logic. We also compare
$Q^{\pth}_k$ with two related quantifiers, one using overlapping tuples
and the other comparing path lengths.

For every fixed $p\in(0,1)$, the random graphs $G_{n,p}$ satisfy the
$0$--$1$ law for $\bbL(Q^{\pth}_1)$. For sparse graphs $G_{n,p_n}$
with $p_n\asymp n^{-\alpha}$ and quadratic irrational $\alpha\in(0,1)$,
we construct a sentence of $\bbL(Q^{\pth}_2)$ whose probability has
limit inferior $0$ and limit superior $1$. This includes the
type~\emph{(A)} model $G_{n,n^{-\alpha}}$.

The type~{(B)} model has two independent directed edge relations
with probabilities $n^{-(1+\alpha_1)}$ and $n^{-(1-\alpha_2)}$, where
$0<\alpha_1<\alpha_2<1/4$ and $1,\alpha_1,\alpha_2$ are linearly
independent over $\mathbb Q$. Here the first-order $0$--$1$ law implies
the $0$--$1$ law for $\bbL(Q^{\pth}_k)$ provided that, for each fixed
pair of first-order step formulas of arity at most $k$, the lengths of
all unique shortest admissible walks are bounded by a constant with
high probability, uniformly in the endpoints and parameters.
The same failure of convergence as in type~{(A)} occurs whenever
$(1-\alpha_2)/(1-m\alpha_1)$ is quadratic irrational for some integer
$m\geq0$ with $m\alpha_1<\alpha_2$. This includes every admissible
pair with quadratic irrational $\alpha_2$.
\end{abstract}

\maketitle

\numberwithin{equation}{section}
\setcounter{section}{-1}


\section{Introduction}

Shelah and Spencer \cite{Sh:304} proved that, for each irrational
$\alpha\in(0,1)$, the sparse random graphs $G_{n,n^{-\alpha}}$ satisfy
the first-order $0$--$1$ law. Thus the limiting probability of each
first-order sentence is either $0$ or $1$. In a stronger logic, one can
sometimes interpret a growing segment of arithmetic and use it to
construct a sentence whose probability does not converge. Shelah
\cite{Sh:1062} studied this question for least fixed-point logic on
sparse random graphs.

For dense random graphs, Haber, Hershko, Mirabi and Shelah
\cite{HHMS25} showed that, for every fixed $p\in(0,1)$, first-order
logic with the H\"artig quantifier can interpret a segment of arithmetic
in $G_{n,p}$. Consequently, for each such $p$, there is a sentence of
this logic whose probability does not converge.

In this paper we ask what happens when we add a path quantifier to
first-order logic. To describe $Q^{\pth}_k$, think of the $k$-tuples
of a structure as the vertices of a directed graph. Two formulas
specify the possible steps. At a tuple which has a successor under
the first formula we use only successors given by that formula.
At every other tuple we use the second formula. The quantifier says
that there is a unique shortest walk from the initial tuple to the
terminal tuple. Thus a walk of length zero is allowed when the
two tuples are equal.

After fixing notation and describing the random structures in Section~1,
we study the expressive power of these quantifiers in Section~2.
Every $\bbL(Q^{\pth}_j)$-formula can be expressed in $\bbL(Q^{\pth}_k)$ whenever $1\leq j\leq k$. We also consider a quantifier
$Q^{\qth}_k$ in which consecutive tuples overlap, and a quantifier
$Q^{\rth}_k$ which compares path lengths. The first agrees with
$Q^{\pth}_1$ when $k=1$. On finite structures we obtain
\[
 \bbL(Q^{\qth}_k) \leq \bbL(Q^{\pth}_k)\leq\bbL(Q^{\rth}_k)
 \leq\bbL(Q^{\pth}_{2k}) \leq \bbL_{\LFP}.
\]

In Section~3 we prove that $G_{n,p}$ satisfies the $0$--$1$ law for
$\bbL(Q^{\pth}_1)$ whenever $p\in(0,1)$ is fixed. For the directed
structures $G_{n;\bar\alpha}$, we show how to deduce the
$\bbL(Q^{\pth}_k)$ law from the first-order law under a uniform bound
on the lengths of unique shortest paths.

In Section~\ref{failure-section} we prove that the convergence law
fails for $\bbL(Q^{\pth}_2)$ on graphs of type~\emph{(A)} with
quadratic irrational exponent. We construct long unique shortest paths
on pairs and use their first coordinates to define finite linear
orders. Truncated arithmetic on these orders gives a sentence with
probabilities whose limit inferior is $0$ and whose limit superior is $1$
(Theorem~\ref{quadratic-failure}). For type~\emph{(B)} we use $R_1$
to define a set of vertices and $R_2$ to interpret a sparse undirected
graph on this set. This gives the same failure whenever
$(1-\alpha_2)/(1-k\alpha_1)$ is quadratic irrational for some fixed
integer $k\geq0$ with $k\alpha_1<\alpha_2$
(Theorem~\ref{B-effective-exponent-failure}). Two such pairs are given in Example~\ref{B-explicit-counterexamples}.

\section{Preliminaries}
We first fix our notation and recall the two random models that we use below.

\begin{notation}
\begin{itemize}
\item Throughout the paper our vocabularies are finite and relational. Unless
otherwise stated, all structures are finite.
\item For a structure $M$, let
$|M|$ denote its universe and let $\|M\|$ denote its cardinality.
\item We
write $M^k$ for the set of $k$-tuples from $|M|$ and $|\bar z|$ for
the length of a tuple $\bar z$.
\item Set $[n]=\{1,\ldots,n\}$ and
$ \bbN_{<n}=\bigl(\{0,\ldots,n-1\},<\bigr)$.

\item The symbol $\TV$ stands for truth value.

\item By $p_n\asymp n^{-\alpha}$ we mean $p_n n^\alpha$ is bounded above and below by
fixed positive constants for all sufficiently large $n$.
\end{itemize}
\end{notation}

\begin{definition}
Let $\langle M_n:n<\omega\rangle$ be a sequence of random finite
structures in a fixed vocabulary and let $\cL$ be a logic.
\mn
\begin{enumerate}
\item[(a)] A property holds \emph{with high probability} if the
probability that $M_n$ has this property tends to $1$ as $n\to\infty$.
\sn
\item[(b)] The sequence satisfies the $0$--$1$ law for $\cL$ if, for
every sentence $\sigma\in\cL$,
\[
 \lim_{n\to\infty}\Prob(M_n\models\sigma)
\]
exists and belongs to $\{0,1\}$.
\sn
\item[(c)] The sequence satisfies the convergence law for $\cL$ if
this limit exists for every sentence $\sigma\in\cL$.
\end{enumerate}
\end{definition}

For two logics $\cL_0,\cL_1$ we write $\cL_0\leq\cL_1$ if every
$\cL_0$-formula is equivalent, on finite structures and with the same
free variables, to an $\cL_1$-formula.

We write $\bbL_{\LFP}$ for least fixed-point logic, obtained by adding
least fixed points of positive formulas to first-order logic. If
$\Delta$ is a finite set of sentences, the $\Delta$-type of a structure
$A$ is the set $\tp_\Delta(A)=\{\varphi\in\Delta:A\models\varphi\}$.

\begin{definition}
Let $E$ be a binary relation symbol in $\tau$, and let
$\langle M_s:s\in I\rangle$ be a family of $\tau$-structures with
pairwise disjoint universes. Their \emph{$E$-sum}
$M=\bigoplus_{s\in I}M_s$ has universe $\bigcup_{s\in I}|M_s|$.
The interpretation $E^M$ is the equivalence relation with classes
$|M_s|$ for $s\in I$. For each $R\in\tau\setminus\{E\}$ we put
$
 R^M=\bigcup_{s\in I}R^{M_s}.
$
\end{definition}
We use the two random models of \cite{Sh:1062}, with the arithmetic
hypotheses on the exponents specified below.
\begin{definition}
\label{random-models-AB}
\begin{enumerate}
\item[(A)] Fix an irrational $\alpha\in(0,1)$. Let $G_n=G_{n,1/n^\alpha}$
be the Erd\H{o}s--R\'enyi random graph on $[n]=\{1,\ldots,n\}$ in
which each unordered pair of distinct vertices is an edge,
independently, with probability $n^{-\alpha}$.
\sn
\item[(B)] Fix irrational reals
$0<\alpha_1<\alpha_2<\frac14$ and assume that
$1,\alpha_1,\alpha_2$ are linearly independent over $\bbQ$.  Set
$\bar\alpha=(\alpha_1,\alpha_2)$.  Let $
   G_n=G_{n;\bar\alpha}=([n],R_1,R_2)$
be the structure with two irreflexive binary relations on $[n]$.
For each ordered pair $(a,b)$ of distinct vertices, put
\begin{itemize}
\item $\Prob\bigl(R_1(a,b)\bigr)=n^{-(1+\alpha_1)}$,

\item $\Prob\bigl(R_2(a,b)\bigr)=n^{-(1-\alpha_2)}.$
\end{itemize}

All these choices, for the two relations and for the different ordered
pairs, are mutually independent.
\end{enumerate}
We refer to these as the random models of type \emph{(A)} and
\emph{(B)}, respectively.
\end{definition}
In type~\emph{(A)} the edge relation is symmetric. In
type~\emph{(B)} both relations are directed, and the probability of an
$R_1$-edge is smaller than that of an $R_2$-edge. This difference is
used in the path constructions of \cite{Sh:1062}. The next observation
shows what can happen to the first-order $0$--$1$ law if we allow a
rational value of $\alpha_1$. For this observation we retain the
edge probabilities and independence in~\emph{(B)} and drop its
arithmetic hypotheses.
The observation is an analogue of the classical Poisson phenomenon, which also arise in the analysis of sparse random graphs by Shelah and Spencer \cite{Sh:304}.

\begin{observation}
\label{random-model-B-critical}
Assume $m$ is an integer with $m\geq5$, $\alpha_1=1/m$, and $\alpha_2\in(\alpha_1,1/4)$.  Then there is a first-order sentence $\sigma_m$ such that
$$
 \Prob(G_{n;\bar\alpha}\models\sigma_m)
 \longrightarrow 1-e^{-1}.
$$
\end{observation}

\begin{PROOF}{\ref{random-model-B-critical}}
Let $\sigma_m$ be the sentence
\[
\sigma_m:=\exists x_0,\ldots,x_m
\left[( \bigwedge_{i<j \leq m} x_i \neq x_j )
\wedge (\bigwedge_{i<m}R_1(x_i,x_{i+1}))\right].
\]
Let $X_n$ count the ordered simple directed $R_1$-paths of length $m$.
Write $(n)_j=n(n-1)\cdots(n-j+1)$. Since each required edge has
probability $n^{-(m+1)/m}$, we have
\[
 \mathbb E(X_n)=(n)_{m+1}n^{-(m+1)}\longrightarrow1.
\]
For any nonempty proper subgraph $J$ of a directed path of length
$m$, we have $e(J)\leq m-1$ and $v(J)\geq e(J)+1$. In particular,
\[
 -v(J)+\frac{m+1}{m}e(J)
 \leq -1+\frac{e(J)}m<0.
\]
We show that $\mathbb E((X_n)_t)\to1$ for each fixed $t\geq2$.
Consider an ordered family of $t$ distinct paths. Partition it into
the connected components of the graph in which two paths are adjacent
if they share a vertex. In each component begin with one path and add
the others in an order such that each meets the union of its
predecessors. The first path contributes zero to the exponent
$v-(m+1)e/m$. If the intersection $J$ of the next path with this union
is proper, the exponent changes by $-v(J)+(m+1)e(J)/m\leq-1/m$.
If the union already contains the whole path, the exponent stays the
same. In a component with at least two paths the second intersection
is proper, since the edges of a simple directed path determine its
ordered vertex sequence.

For a fixed intersection pattern whose union has $v$ vertices and $e$ distinct directed edges, there are $O(n^v)$ realizations, and each occurs with probability $n^{-(m+1)e/m}$. It follows that a family with a vertex overlap has total exponent at most $-1/m$. There are only finitely many intersection patterns for fixed $t$ and $m$, so all such families together contribute $o(1)$.
The vertex-disjoint families contribute
$(n)_{t(m+1)}n^{-t(m+1)}\to1$. By the factorial moment criterion, $X_n\Longrightarrow\operatorname{Poisson}(1)$. Therefore
\[
 \Prob(G_{n;\bar\alpha}\models\sigma_m)
 =\Prob(X_n>0)\longrightarrow1-e^{-1}.
\]
\end{PROOF}

Similar Poisson limits occur in other random graph models. Mirabi and Shelah \cite{MS26} give an example in which the existence of a star component witnesses the failure of the first-order $0$--$1$ law after pruning. Haber, Mirabi and Shelah \cite{HMS26} study random geometric graphs on the torus. At the threshold for $k$-vertex components, they show that the numbers of components of the different feasible connected types on $k$ vertices converge jointly to independent Poisson random variables.

To express uniqueness of a shortest path in least fixed-point logic,
we will compare the stages at which tuples enter a simultaneous induction.

\begin{lemma}\label{lfp-stage-comparison} (see \cite[\S3]{GS86})
Let
$
 \bar\Phi=\langle
 \Phi_\ell(R_0,\ldots,R_{r-1},\bar x_\ell,\bar z):\ell<r\rangle
$
be a finite simultaneous induction, where $1\leq r<\omega$,
each $\Phi_\ell$ is an $\bbL_{\LFP}$-formula in the expanded
vocabulary, and every occurrence of each $R_j$ is positive. For a structure $M$
and parameter tuple $\bar c$, let
$
 \bar R^0=\langle\varnothing:\ell<r\rangle,$
$ R^{i+1}_\ell=
 \{\bar a:M\models
 \Phi_\ell[\bar R^i,\bar a,\bar c]\},
$
and, for $\bar a\in R^\infty_\ell=\bigcup_{i<\omega}R^i_\ell$, let
\[
 \rho_\ell(\bar a)=\min\{i:\bar a\in R^i_\ell\},
\]
where $\rho_\ell(\bar a)=\infty$ when
$\bar a\notin R^\infty_\ell$.  Then, for every
$\ell_0,\ell_1<r$, there are formulas
$\operatorname{SC}^{\le}_{\ell_0,\ell_1}$ and
$\operatorname{SC}^{<}_{\ell_0,\ell_1}$ of $\bbL_{\LFP}$ such that, on
finite structures,
\[
\begin{split}
M\models\operatorname{SC}^{\le}_{\ell_0,\ell_1}
 [\bar a,\bar b,\bar c]
&\quad\Longleftrightarrow\quad
 \rho_{\ell_0}(\bar a)\le\rho_{\ell_1}(\bar b)<\infty,\\
M\models\operatorname{SC}^{<}_{\ell_0,\ell_1}
 [\bar a,\bar b,\bar c]
&\quad\Longleftrightarrow\quad
 \rho_{\ell_0}(\bar a)<\rho_{\ell_1}(\bar b).
\end{split}
\]
\end{lemma}

\begin{PROOF}{\ref{lfp-stage-comparison}}
We explain the reduction to the stage comparison for a single
induction in \cite[\S3]{GS86}. Suppose first that $M$ has two distinct
elements $c_0,c_1$. Use distinct words over $\{c_0,c_1\}$ of one
fixed length to label the $r$ relations. Represent $(\ell,\bar a)$
by its label followed by $\bar a$, padding to the maximum arity with
$c_0$. In the clause for label $\ell$, use $\Phi_\ell$ with each
$R_j(\bar t)$ replaced by membership of the code of $(j,\bar t)$
in the single relation being defined. Exclude tuples which are not
codes. This is a positive induction, and an induction on $i$ shows
that the code of $(\ell,\bar a)$ belongs at stage $i$ exactly when
$\bar a\in R_\ell^i$. Thus the comparison on codes compares the
original stages without a shift. The strict comparison allows the
second tuple to have rank $\infty$. For the displayed weak comparison
also require the second tuple to belong to the fixed point.
Existentially quantify the two distinct elements used for the labels.
The result is independent of their choice. On universes of size at
most one the comparisons are first-order definable by a finite case
distinction on the atomic diagram, since the vocabulary is finite.
\end{PROOF}


\section {The Path Logic}
We begin with paths on tuples. We then consider two variants,
one in which consecutive tuples overlap and one in which the lengths
of two paths can be compared.
\begin{definition}
\label{e2}
Let $k\geq1$. In the formation rules below, bound variables are
chosen fresh. Endpoint tuples may have repeated entries. We define
the syntax and semantics of $Q^{\pth}_k$ as follows.
\mn
\begin{enumerate}
\item[(A)] Let $\bar x=\langle x_i:i<k\rangle$ and
$\bar y=\langle y_i:i<k\rangle$ be the tuples of bound variables,
and let $\bar x',\bar y'$ be $k$-tuples of endpoint variables.
Given formulas $\psi_1(\bar x,\bar y,\bar z)$ and
$\psi_2(\bar x,\bar y,\bar z)$, put
\[
 \psi(\bar x',\bar y',\bar z)=
 (Q^{\pth}_k\bar x,\bar y)
 [\psi_1(\bar x,\bar y,\bar z),\psi_2(\bar x,\bar y,\bar z),
   \bar x',\bar y'].
\]
This is a formula whose free variables are among $\bar x',\bar y',\bar z$.
\sn
\item[(B)] Let $M$ be a structure, let $\bar b_1,\bar b_2\in M^k$,
and fix $\bar c\in M^{|\bar z|}$. Then
\[
 M\models\psi[\bar b_1,\bar b_2,\bar c]
\]
if and only if there are $m<\omega$, a sequence
$\bar a=\langle\bar a_\ell:\ell\leq m\rangle$, and a word $\eta$
satisfying the following conditions.
\sn
\begin{enumerate}
\item[$(a)$] $\bar a_\ell\in M^k$ for every $\ell\leq m$;
\sn
\item[$(b)$] $\bar a_0=\bar b_1$ and $\bar a_m=\bar b_2$;
\sn
\item[$(c)$] $\eta\in\{1,2\}^m$;
\sn
\item[$(d)$] if $\ell<m$, then
$
 M\models\psi_{\eta(\ell)}[\bar a_\ell,\bar a_{\ell+1},\bar c],
$
and, if $\eta(\ell)=2$, then
$
 M\models\neg(\exists\bar y)\psi_1(\bar a_\ell,\bar y,\bar c);
$
\sn
\item[$(e)$] there are no $m'\leq m$, a sequence
$\bar a'=\langle\bar a'_\ell:\ell\leq m'\rangle\neq\bar a$, and
$\eta'\in\{1,2\}^{m'}$ satisfying items $(a)$--$(d)$ with
$m',\bar a',\eta'$ in place of $m,\bar a,\eta$.
\end{enumerate}
We call $\bar a$ the \emph{$\psi$-path} from $\bar b_1$ to $\bar b_2$.
Clause $(d)$ gives priority to $\psi_1$ at the current tuple. Clause
$(e)$ says that $\bar a$ is the unique shortest admissible walk. In
particular, it has no repeated state. If $\bar b_1=\bar b_2$, it
consists of that tuple alone.
\sn
\item[(C)] For a vocabulary $\tau$, the formulas of
$\bbL(Q^{\pth}_k)(\tau)$ are obtained from the atomic $\tau$-formulas
by closing under $\neg,\wedge,(\exists x)$ and the formation rule in (A).

\item[(D)] We define $\bbL(Q^{\pth}_1,\dotsc,Q^{\pth}_k)$ in the same way.
\end{enumerate}
\end{definition}
The arity of the state tuples can always be increased. In the presence
of a definable coding of pairs, it can also be reduced on the coded set.
\begin{lemma}\label{arity}
1) If $1\le j\le k$, then $\bbL(Q^{\pth}_j)\le\bbL(Q^{\pth}_k)$.

2) Let $P\subseteq |M|$ and $F:P^2\longrightarrow |M|$ be an
injective pairing map. If $P$ and the graph of $F$ are definable
in the target logic $\bbL(Q^{\pth}_1)$, with parameters allowed,
then applications of $Q^{\pth}_2$ to
relations on $P^2$ can be translated into applications of
$Q^{\pth}_1$ on the image of $F$. In particular, if $M$ is finite, then
$|P|^2\le\|M\|$.
\end{lemma}

\begin{PROOF}{\ref{arity}}
For (1), represent $(a_1,\ldots,a_j)$ by the $k$-tuple obtained by
repeating $a_j$ in the last $k-j$ coordinates. Restrict both step
relations to tuples of this form. Taking codes then preserves the
endpoints, the available steps, and the length of each walk.

\medskip
\noindent
To prove (2), let $\rho(x_0,x_1,u)$ define the graph of $F$ on $P^2$,
and set
\[
D(u)=(\exists x_0,x_1)
[P(x_0)\wedge P(x_1)\wedge\rho(x_0,x_1,u)].
\]
Then $D(M)=F[P^2]$, and by injectivity of $F$,
$
F:P^2\longrightarrow D(M)
$
is a bijection.
Let
\[
\varphi(\bar u,\bar v,\bar z)=
(Q^{\pth}_2\bar x,\bar y)
[\psi_1(\bar x,\bar y,\bar z),
 \psi_2(\bar x,\bar y,\bar z),\bar u,\bar v]
\]
be an application of $Q^{\pth}_2$ in which the path variables range
over $P^2$. Set $\bar x=(x_0,x_1)$ and $\bar y=(y_0,y_1)$. By
induction on the formulas occurring in $\varphi$, assume that
$\psi_1,\psi_2$ have already been translated. For $\ell=1,2$ define
$\widehat\psi_\ell(s,t,\bar z)$ by
\[
\begin{split}
{}&D(s)\wedge D(t)\wedge
(\exists x_0,x_1,y_0,y_1)\big[ P(x_0)\wedge P(x_1)\wedge
P(y_0)\wedge P(y_1)\\
&\wedge\rho(x_0,x_1,s)\wedge\rho(y_0,y_1,t)
\wedge\psi_\ell((x_0,x_1),(y_0,y_1),\bar z)\big].
\end{split}
\]
For $\bar u=(u_0,u_1)$ and $\bar v=(v_0,v_1)$ let $\widehat\varphi(\bar u,\bar v,\bar z)$ be defined as
\[
\begin{split}
{}&
(\exists s,t)\big[\rho(u_0,u_1,s)\wedge\rho(v_0,v_1,t)\\
&\wedge
(Q^{\pth}_1 p,q)
[\widehat\psi_1(p,q,\bar z),
 \widehat\psi_2(p,q,\bar z),s,t]\big].
\end{split}
\]
We claim that for all $\bar b_0,\bar b_1\in P^2$,
\[
M\models\varphi[\bar b_0,\bar b_1,\bar c]
\quad\Longleftrightarrow\quad
M\models\widehat\varphi[\bar b_0,\bar b_1,\bar c].
\]

To see this, apply $F$ to each state of a walk in $P^2$. The resulting
map is a length-preserving bijection onto the walks in $D(M)$. A state
has a $\psi_1$-successor in $P^2$ exactly when its code has a
$\widehat\psi_1$-successor. Thus the bijection respects priority and
takes a unique shortest walk to a unique shortest walk.

Applying this construction recursively gives the translation for
formulas in which every pair-path quantifier ranges over $P^2$.
The same substitution works with $P$ and the graph of $F$ named
as predicates. In particular, first-order definitions of these
predicates suffice. Finally, if $M$ is finite, then by
injectivity
$
|P|^2=|P^2|=|F[P^2]|\le \|M\|.
$
\end{PROOF}

\begin{remark}
By Lemma~\ref{arity}(1), adding $Q^{\pth}_1,\ldots,Q^{\pth}_{k-1}$
to $\bbL(Q^{\pth}_k)$ does not increase its expressive power.
\end{remark}

We next give an upper bound on the expressive power of path logic.
\begin{theorem}
\label{e52}
For every $k\geq1$, each $\bbL(Q^{\pth}_k)$-formula is equivalent on
finite structures to an $\bbL_{\LFP}$-formula with the same free variables.
\end{theorem}

\begin{PROOF}{\ref{e52}}
We proceed by induction on formulas. The Boolean connectives and
first-order quantifiers preserve the required equivalence. It remains
to translate an application of $Q^{\pth}_k$.
Let
\[
 \chi(\bar u,\bar v,\bar z)=
 (Q^{\pth}_k\bar x,\bar y)
 [\psi_1(\bar x,\bar y,\bar z),
  \psi_2(\bar x,\bar y,\bar z),\bar u,\bar v],
\]
where $\bar x,\bar y,\bar u,\bar v$ are $k$-tuples and, by the induction
hypothesis, $\psi_1,\psi_2\in\bbL_{\LFP}(\tau)$.  We shall construct an
$\bbL_{\LFP}(\tau)$-formula equivalent to $\chi$.
Fix a finite $\tau$-structure $M$ and parameters
$\bar c\in M^{|\bar z|}$.
Define $\vartheta(\bar x,\bar y,\bar z)$ by
\[
 \vartheta(\bar x,\bar y,\bar z):=
 \psi_1(\bar x,\bar y,\bar z)\vee
 \bigl(\psi_2(\bar x,\bar y,\bar z)\wedge
 \neg(\exists\bar w)\psi_1(\bar x,\bar w,\bar z)\bigr),
\]
and let $E=E_{\bar c}$ be the binary relation on $M^k$ defined by
$E(\bar a,\bar b)$ iff
$M\models\vartheta[\bar a,\bar b,\bar c]$.
The definition of $\vartheta$ gives the following description of admissible walks.

\mn
\noindent
\begin{itemize}
\item[$\boxplus_1:$] Fix endpoint values $\bar b_0,\bar b_1$. For a
sequence $\langle\bar a_i:i\leq m\rangle$, there is a word
$\eta\in\{1,2\}^m$ satisfying Definition~\ref{e2}(B)(a)--(d) with
this sequence and these endpoints if and only if
$\bar a_0=\bar b_0$, $\bar a_m=\bar b_1$, and
$E(\bar a_i,\bar a_{i+1})$ for every $i<m$.
\end{itemize}

It remains to express clause (e). For reachable endpoints write
\[
 d_E(\bar b_0,\bar b_1)=
 \min\{m:\text{there is an $E$-walk of length $m$ from $\bar b_0$
 to $\bar b_1$}\},
\]
so that $M\models\chi[\bar b_0,\bar b_1,\bar c]$ precisely when this
distance is defined and exactly one walk realizes it. To test
uniqueness, we keep track of a single walk and of two walks advancing
one step at a time. We use the following simultaneous induction on
$D(\bar s,\bar t)$, $A(\bar s,\bar x,\bar y)$ and
$B(\bar s,\bar x,\bar y)$.
\begin{itemize}
\item[(i)] $D'(\bar s,\bar t)\ \leftrightarrow\ {}
 D(\bar s,\bar t)\vee \bar s=\bar t\vee
 (\exists\bar r)
 \bigl(D(\bar s,\bar r)\wedge
       \vartheta(\bar r,\bar t,\bar z)\bigr),$

\item[(ii)] $A'(\bar s,\bar x,\bar y)\ \leftrightarrow\ {}
 A(\bar s,\bar x,\bar y)\vee
 (\bar x=\bar s\wedge\bar y=\bar s)\notag\\
 \vee(\exists\bar r,\bar q)
 \bigl(A(\bar s,\bar r,\bar q)\wedge
       \vartheta(\bar r,\bar x,\bar z)\wedge
       \vartheta(\bar q,\bar y,\bar z)\bigr),$

\item[(iii)] $B'(\bar s,\bar x,\bar y)\ \leftrightarrow\ {}
 B(\bar s,\bar x,\bar y)\notag\\
\vee(\exists\bar r,\bar q)
 \bigl(\vartheta(\bar r,\bar x,\bar z)\wedge
       \vartheta(\bar q,\bar y,\bar z)\wedge\notag\\
\hspace{38mm}
       [B(\bar s,\bar r,\bar q)\vee
        (A(\bar s,\bar r,\bar q)\wedge\bar x\ne\bar y)]\bigr).$
\end{itemize}
Start with $D_0=A_0=B_0=\varnothing$, and denote the relations at
stage $i$ by $D_i,A_i,B_i$. We claim that for each $i\geq1$ the
following hold.

\begin{enumerate}
\item[$(\alpha)$]
$D_i(\bar s,\bar t)$ iff there is an $E$-walk from $\bar s$ to $\bar t$
of length at most $i-1$;

\item[$(\beta)$]
$A_i(\bar s,\bar x,\bar y)$ iff for some $m\le i-1$ there are $E$-walks
$
 \langle\bar a_j:j\le m\rangle,$
and
$ \langle\bar b_j:j\le m\rangle$
of the same length $m$, both starting at $\bar s$, with
$\bar a_m=\bar x$ and $\bar b_m=\bar y$;

\item[$(\gamma)$]
$B_i(\bar s,\bar x,\bar y)$ iff the two walks in $(\beta)$ can be chosen
distinct as sequences of vertices.
\end{enumerate}
These assertions follow by induction on $i$. For $(\gamma)$, take two
distinct walks of equal length. If their prefixes of length one less
are distinct, they already satisfy $B$ at the preceding stage. If the
prefixes agree, the walks differ at their last vertices, so the
$A\wedge\bar x\ne\bar y$ disjunct applies. Conversely, each extension
in (iii) either retains an earlier difference or produces one at the
new endpoints.
Let $\rho_D,\rho_A,\rho_B$ denote the first stage at which the
indicated tuple enters the corresponding relation. By $(\alpha)$,
$\rho_D(\bar s,\bar t)=d_E(\bar s,\bar t)+1$ whenever $\bar t$ is
reachable from $\bar s$. To describe $\rho_B$, put
\[
\begin{split}
 \mu_E(\bar s,\bar t)=\min\{m:\ &\text{there are two distinct
 $E$-walks} \\
 &\text{of length $m$ from $\bar s$ to $\bar t$}\}.
\end{split}
\]
where $\mu_E(\bar s,\bar t)=\infty$ if there are no such two walks.
Then, by $(\gamma)$,
$
 \rho_B(\bar s,\bar t,\bar t)=\mu_E(\bar s,\bar t)+1,
$
with the convention $\infty+1=\infty$.

By Lemma~\ref{lfp-stage-comparison},
there is an $\bbL_{\LFP}$-formula
$
 \operatorname{SC}_{D<B}(\bar s,\bar t,\bar x,\bar y,\bar z)
$
such that, in every finite structure,
\[
 M\models
 \operatorname{SC}_{D<B}
 [\bar s,\bar t,\bar x,\bar y,\bar c]
 \quad\Longleftrightarrow\quad
 \rho_D(\bar s,\bar t)<\rho_B(\bar s,\bar x,\bar y),
\]
where $\rho_B=\infty$ when the indicated tuple never enters the fixed
point. Set $ \chi^*(\bar u,\bar v,\bar z):=
 \operatorname{SC}_{D<B}(\bar u,\bar v,\bar v,\bar v,\bar z).$ We show that
\[
 M\models\chi[\bar b_0,\bar b_1,\bar c]
 \quad\Longleftrightarrow\quad
 M\models\chi^*[\bar b_0,\bar b_1,\bar c].
\]

Fix $\bar b_0,\bar b_1\in M^k$. If $\bar b_1$ is unreachable from
$\bar b_0$, then $\rho_D(\bar b_0,\bar b_1)=\infty$ and both
formulas are false. Otherwise, let $d=d_E(\bar b_0,\bar b_1)$.
At least one walk has length $d$, and no walk is shorter. If two
distinct walks have length $d$, then
$\rho_B(\bar b_0,\bar b_1,\bar b_1)=d+1=\rho_D(\bar b_0,\bar b_1)$.
If exactly one walk has length $d$, the $B$-rank is strictly greater
than $d+1$, possibly infinite. Thus the strict stage comparison
in $\chi^*$ expresses exactly clause~\ref{e2}(B)(e). Together with
$\boxplus_1$ this proves the equivalence and completes the induction.
\end{PROOF}

\begin{lemma}
\label{arith-order}
Let $A$ be a nonempty finite linearly ordered set. With predicates
for $A$ and its order, the following definitions are uniform. On the ranks $0,\ldots,|A|-1$, truncated addition and
multiplication are uniformly definable in $\bbL(Q^{\pth}_1)$.
The same logic uniformly defines whether $|A|$ is even.
\end{lemma}

\begin{PROOF}{\ref{arith-order}}
Identify each element of $A$ with its rank, starting at $0$, and
relativize the quantifiers of the arithmetic construction to $A$.
If $A$ and its order are given by formulas in an ambient structure,
substitute those formulas for the predicates after relativization.
Their own bound variables still range over the ambient structure.
Write $\operatorname{Suc}(x,y)$
when $y$ is the immediate successor of $x$. We will use the following
observation twice. Suppose a definable step relation has exactly two
walks from one endpoint to another, of lengths $r$ and $s$.
If $r<s$ or $s<r$, the shorter walk is uniquely shortest. If $r=s$,
both are shortest. Thus the negation of the corresponding
$Q^{\pth}_1$-formula expresses equality of the two lengths.

First assume $2\leq a\leq b$ and let
\[
 \operatorname{G}(b,c):=(\exists u)
   (\operatorname{Suc}(b,u)\wedge u<c).
\]
Assume $\operatorname{G}(b,c)$ holds, equivalently $c\geq b+2$.
Define
\[
\begin{split}
 E^+_{a,b,c}(x,y):={}&
  (\operatorname{Suc}(x,y)\wedge y\leq a)\\
 &\vee(x=0\wedge\operatorname{Suc}(b,y))\\
 &\vee(b<x\wedge\operatorname{Suc}(x,y)\wedge y<c)\\
 &\vee(\operatorname{Suc}(x,c)\wedge y=a).
\end{split}
\]
There are exactly two $E^+_{a,b,c}$-walks from $0$ to $a$.
One follows $0,1,\ldots,a$ and has length $a$. The other follows
$0,b+1,\ldots,c-1,a$ and has length $c-b$. Indeed, $a\leq b$
separates the interiors of these two walks, and $a\geq2$ separates
their endpoints. It follows that
\[
 \neg (Q^{\pth}_1x,y)
 [E^+_{a,b,c}(x,y),x\neq x,0,a]
 \quad\Longleftrightarrow\quad a+b=c.
\]
We can now define $\operatorname{Add}(a,b,c)$. For $2\leq a\leq b$
use the formula
\[
 \operatorname{G}(b,c)\wedge
 \neg (Q^{\pth}_1x,y)
 [E^+_{a,b,c}(x,y),x\neq x,0,a].
\]
For $a=0$ use $c=b$, and for $a=1$ use $\operatorname{Suc}(b,c)$.
Interchange $a$ and $b$ when $b<a$. This defines truncated addition.

For multiplication first assume $3\leq b\leq a$ and
set $ J_a(x,y):=\operatorname{Add}(x,a,y).$

This is a partial function and every step increases the rank by $a$.
Hence
\[
 (Q^{\pth}_1x,y)[J_a(x,y),x\neq x,0,c]
\]
holds exactly when $c=qa$ for some nonnegative integer $q$. Assume
that this formula holds, and let $d$ be such that $d<c$ and
$\operatorname{Add}(a,a,d)$ holds. Then
$d=2a$ and $q\geq3$.  Define
\[
\begin{split}
 E^\times_{a,b,c,d}(x,y):={}&
 (1\leq x\wedge\operatorname{Suc}(x,y)\wedge y\leq b)\\
 &\vee(x=1\wedge y=d)\\
 &\vee(a<x\wedge\operatorname{Add}(x,a,y)\wedge y<c)\\
 &\vee(\operatorname{Add}(x,a,c)\wedge y=b).
\end{split}
\]
As before, there are exactly two walks from $1$ to $b$, namely
$
 1,2,\ldots,b$ of length $b-1$ and
$ 1,2a,3a,\ldots,(q-1)a,b$
of length $q-1$.  The first branch stays at ranks at
most $b\leq a$, while the internal vertices of the second branch have
rank at least $2a>b$, so the two branches have disjoint interiors.
It follows that
\[
 \neg (Q^{\pth}_1x,y)
 [E^\times_{a,b,c,d}(x,y),x\neq x,1,b]
 \quad\Longleftrightarrow\quad q=b
 \quad\Longleftrightarrow\quad ab=c.
\]
We obtain a single formula for multiplication by treating the small
factors separately. For $3\leq b\leq a$ use
\[
\begin{split}
 &(Q^{\pth}_1x,y)[J_a(x,y),x\neq x,0,c]\\
 &\quad\wedge(\exists d)\bigl[d<c\wedge\operatorname{Add}(a,a,d)\\
 &\hspace{19mm}\wedge\neg(Q^{\pth}_1x,y)
 [E^\times_{a,b,c,d}(x,y),x\neq x,1,b]\bigr].
\end{split}
\]
If $ab=c$ in this case, then $2a<c$, so $d=2a$ belongs to $A$.
For $b=0,1,2$ use $c=0$, $c=a$ and $\operatorname{Add}(a,a,c)$,
respectively. Interchange the factors when $a<b$.

Finally, let $t=|A|-1$ be the last element of $A$ and define
\[
 J(x,y):=(\exists z)
 (\operatorname{Suc}(x,z)\wedge\operatorname{Suc}(z,y)).
\]
Then
\[
 (Q^{\pth}_1x,y)[J(x,y),x\neq x,0,t]
\]
holds precisely when $t$ is even. Since $t=|A|-1$, its negation
tests whether $|A|$ is even. This includes the singleton order, for
which the walk from $0$ to $t$ has length zero.
\end{PROOF}
\begin{claim}
\label{e58}
Assume that $M$ is an $E$-sum of finite linear orders, in the
vocabulary $\{\leq,E\}$.  There is a formula
$\varphi(a,c)\in\bbL(Q^{\pth}_1)$ such that, whenever
$a,c$ are the first elements of two distinct $E$-classes $A,C$ and
there are three distinct elements outside $A\cup C$, then
\[
 M\models \varphi[a,c]
 \quad\Longleftrightarrow\quad
 |C|=|A|+1.
\]
\end{claim}

\begin{PROOF}{\ref{e58}}
Set
\[
\begin{split}
 \operatorname{Suc}(x,y)&:=
 x<y\wedge\neg(\exists z)(x<z\wedge z<y),\\
 \operatorname{Min}(x)&:=\neg(\exists y)(y<x),\\
 \operatorname{Max}(x)&:=\neg(\exists y)(x<y).
\end{split}
\]
Fix the first elements $a,c$ of $A,C$ and choose three distinct
vertices $p,r,q$ outside $A\cup C$. We use $p$ as a common initial
vertex and $q$ as a common terminal vertex. The additional vertex $r$
lengthens the walk through $A$ by one step. Let
$\theta(x,y;a,c,p,r,q)$ be the disjunction of the following formulas.

\begin{itemize}
\item  $x=p\wedge y=r, $
\item  $x=r\wedge y=a,$
\item $E(x,a)\wedge E(y,a)\wedge\operatorname{Suc}(x,y),$
\item  $E(x,a)\wedge\operatorname{Max}(x)\wedge y=q,$
\item $x=p\wedge y=c,$
\item $E(x,c)\wedge E(y,c)\wedge\operatorname{Suc}(x,y),$
\item $E(x,c)\wedge\operatorname{Max}(x)\wedge y=q. $
\end{itemize}

There are exactly two $\theta$-walks from $p$ to
$q$.  The first has length $|A|+2$, and the second has length
$|C|+1$.  Hence
\[
 (Q^{\pth}_1x,y)[\theta(x,y;a,c,p,r,q),x\neq x,p,q]
\]
holds iff these two lengths are different.  Let
$\varphi(a,c)$ say that $a,c$ are minimal elements of distinct
$E$-classes and that for some such $p,r,q$ the above
$Q^{\pth}_1$-formula fails.  This is equivalent to
$|C|=|A|+1$, as required.
\end{PROOF}

\begin{theorem}
\label{e55}
There is a sequence $\langle M_n:n\geq1\rangle$ of finite structures
with universe $[n]$ satisfying the following two conditions.
\begin{enumerate}
\item $\bbL(Q^{\pth}_2)$ uniformly defines a linear order on the universe.
\item there is a sentence
$\sigma\in\bbL(Q^{\pth}_1)$ such that $M_n\models\sigma$ for
infinitely many $n$ and $M_n\not\models\sigma$ for infinitely many
$n$.
\end{enumerate}
\end{theorem}

\begin{PROOF}{\ref{e55}}
For $r\geq1$ let $C_r=(\{0,\ldots,r-1\},\leq)$ with its usual
order. For $n\geq1$ let $m=m(n)$ be the unique integer such that
\[
 \binom m2+m\leq n<\binom{m+1}{2}+(m+1),
\]
and set
$
 m_*=m_*(n):=n-\binom m2.
$
Thus
$m\leq m_*\leq 2m$
and
$ n=1+2+\cdots +(m-1)+m_*.$
Let $M_n$ be a copy on $[n]$ of the disjoint sum
\[
 M_n=C_1\oplus C_2\oplus\cdots\oplus C_{m-1}\oplus C_{m_*}.
\]
Define
\[
 E(x,y):=(x\leq y)\vee(y\leq x).
\]
Then the $E$-classes are precisely the displayed summands and their
sizes are pairwise distinct.

For (1), it is enough to compare the sizes of two $E$-classes, since
each class already has a linear order. To do this we move one step
at a time in both classes, starting at their least elements. With
$\operatorname{Suc},\operatorname{Min},\operatorname{Max}$ as in
Claim~\ref{e58}, put
\[
\begin{split}
 \theta_1(u_0,u_1,v_0,v_1)&:=
 \operatorname{Suc}(u_0,v_0)\wedge
 \operatorname{Suc}(u_1,v_1),\\
 \theta_2(u_0,u_1,v_0,v_1)&:=(u_0\neq u_0).
\end{split}
\]
Define $\Phi(x,y)$ by
\[
\begin{split}
 \Phi(x,y):=(\exists x_0,y_0)\bigl(&
 E(x_0,x)\wedge E(y_0,y)\wedge
 \operatorname{Min}(x_0)\wedge\operatorname{Min}(y_0)\\
 &\wedge
 (Q^{\pth}_2\,(u_0,u_1),(v_0,v_1))
 [\theta_1,\theta_2,(x_0,y_0),(x,y)]\bigr).
\end{split}
\]
Since $\theta_2$ is contradictory, every witnessing path is forced to
move by simultaneous successor steps.  Thus $\Phi(x,y)$ says that
$x$ and $y$ have the same level in their respective $E$-classes.
Consequently
\[
\Theta(a,b):=(\exists x,y)
 \bigl(E(a,x)\wedge\operatorname{Max}(x)\wedge
       E(b,y)\wedge\Phi(x,y)\bigr)
\]
holds iff $|a/E^{M_n}|\leq|b/E^{M_n}|$.  Thus
\[
 x\mathrel{\triangleleft}y\quad:\Longleftrightarrow\quad
 \bigl(E(x,y)\wedge x<y\bigr)\vee
 \bigl(\neg E(x,y)\wedge
       \Theta(x,y)\wedge\neg\Theta(y,x)\bigr)
\]
defines a linear order of the universe.

We now prove (2).  Let
\[
 \operatorname{O}(x):=
 \operatorname{Min}(x)\wedge\operatorname{Max}(x),
\]
and let
\[
 \operatorname{R}(s,t):=
 (Q^{\pth}_1x,y)
 [\varphi(x,y),x\neq x,s,t],
\]
where $\varphi$ is as in Claim~\ref{e58}.
Suppose $m\geq4$. Outside any two classes there are at least
$1+\cdots+(m-2)=(m-1)(m-2)/2\geq3$ vertices. Hence
Claim~\ref{e58} applies to every pair of distinct classes. From the
first element of a class of size $i$, the formula $\varphi$ takes us
to the first element of the class of size $i+1$, if it exists.
Since the class sizes are distinct, this determines the walk at each
step. In particular, if $s$ is the unique member of $C_1$ and $t$ is
the first element of $C_j$, then $\operatorname{R}(s,t)$ holds if
and only if all the sizes $1,\ldots,j$ occur in $M_n$.

Let $\sigma$ be the sentence
\[
 (\exists s)\bigl[
 \operatorname{O}(s)\wedge
 (\forall t)(\operatorname{Min}(t)\rightarrow
              \operatorname{R}(s,t))\bigr].
\]
Then, for all sufficiently large $n$,
\[
 M_n\models\sigma
 \quad\Longleftrightarrow\quad
 m_*(n)=m(n).
\]
For each $m\geq4$, equality holds at $n=\binom m2+m$ and fails at
$n=\binom m2+m+1$. This gives both infinite subsequences in (2).
\end{PROOF}

We now restrict the way in which two consecutive tuples may differ.
At each step we drop the first coordinate and append one new entry.
\begin{definition}
\label{e62}
Let $k\geq 1$.  We define the quantifier $Q^{\qth}_k$ as follows.
\mn
\begin{enumerate}
\item[(A)] Let $\bar x=\langle x_i:i\leq k\rangle$ be a tuple of
bound variables and let $\bar u,\bar v$ be $k$-tuples of endpoint
variables. For step formulas $\varphi_1(\bar x,\bar z)$ and
$\varphi_2(\bar x,\bar z)$, put
\[
 \psi(\bar u,\bar v,\bar z)=
 (Q^{\qth}_k x_0,\ldots,x_k)
 [\varphi_1(\bar x,\bar z),\varphi_2(\bar x,\bar z),
   \bar u,\bar v].
\]
This is a formula whose free variables are among
$\bar u,\bar v,\bar z$.
\sn
\item[(B)] Let $M$ be a structure, let $\bar b_0,\bar b_1\in M^k$,
and fix $\bar c\in M^{|\bar z|}$. Then
\[
 M\models\psi[\bar b_0,\bar b_1,\bar c]
\]
if and only if there are $m<\omega$, a sequence
$\bar a=\langle a_i:i<m+k\rangle$ in $|M|$, and a word $\eta$
satisfying the following conditions.

\begin{enumerate}
\item[$(a)$] $a_i\in M$ for every $i<m+k$;

\item[$(b)$]
$\langle a_i:i<k\rangle=\bar b_0$ and
$\langle a_{m+i}:i<k\rangle=\bar b_1$;

\item[$(c)$] $\eta\in\{1,2\}^m$;

\item[$(d)$] if $\ell<m$, then
$
 M\models
 \varphi_{\eta(\ell)}[a_\ell,\ldots,a_{\ell+k},\bar c],
$
and, if $\eta(\ell)=2$, then
$
 M\models\neg(\exists y)\,
 \varphi_1(a_\ell,\ldots,a_{\ell+k-1},y,\bar c);
$
\item[$(e)$] there are no $m'\leq m$, a sequence
$\bar a'=\langle a'_i:i<m'+k\rangle\neq\bar a$, and
$\eta'\in\{1,2\}^{m'}$ satisfying $(a)$--$(d)$ with
$m',\bar a',\eta'$ in place of $m,\bar a,\eta$ and with the same
initial and terminal $k$-tuples $\bar b_0,\bar b_1$.
\end{enumerate}
\mn
In this case we call $\bar a$ the
$(\bar\varphi,\bar c)$-$Q^{\qth}_k$-path from $\bar b_0$ to
$\bar b_1$. Its states are the successive windows
$\langle a_{i+j}:j<k\rangle$ for $i\leq m$, so its length is $m$.
\item[(C)] For a vocabulary $\tau$, the logic
$\bbL(Q^{\qth}_k)(\tau)$ is the closure of the atomic formulas under
$\neg,\wedge,(\exists x)$ and applications of $Q^{\qth}_k$ as in
clause (A).
\item[(D)] We define $\bbL(Q^{\qth}_1,\ldots,Q^{\qth}_k)$ similarly.
\end{enumerate}
\end{definition}

\begin{theorem}
\label{e12}
For every $k\geq1$ the following hold.
\begin{enumerate}
\item[(1)] $\bbL(Q^{\qth}_k)\leq\bbL(Q^{\pth}_k)$;

\item[(2)] $\bbL(Q^{\pth}_1)\leq\bbL(Q^{\qth}_k)$.
\end{enumerate}
In particular, $\bbL(Q^{\qth}_1)=\bbL(Q^{\pth}_1)$.
\end{theorem}

\begin{PROOF}{\ref{e12}}
We prove both assertions by induction on formulas. Only the path
quantifier requires an argument. For (1) we take consecutive
$k$-tuples of a sequence. For (2) we represent a vertex by a
constant $k$-tuple.

\medskip
\noindent
For (1), suppose
\[
 \psi(\bar u,\bar v,\bar z)=
 (Q^{\qth}_k x_0,\ldots,x_k)
 [\varphi_1(\bar x,\bar z),\varphi_2(\bar x,\bar z),
   \bar u,\bar v]
\]
is in $\bbL(Q^{\qth}_k).$
 By the induction hypothesis we may
assume that $\varphi_1,\varphi_2$  are in
$\bbL(Q^{\pth}_k)$.  For $k$-tuples
$\bar x=\langle x_i:i<k\rangle$ and
$\bar y=\langle y_i:i<k\rangle$, let
\[
 \operatorname{O}_k(\bar x,\bar y):=
 \bigwedge_{i<k-1}y_i=x_{i+1},
\]
where for $k=1$ the conjunction is empty.  For $\ell=1,2$ set
\[
 \theta_\ell(\bar x,\bar y,\bar z)=
 \operatorname{O}_k(\bar x,\bar y)\wedge
 \varphi_\ell(x_0,\ldots,x_{k-1},y_{k-1},\bar z).
\]
We show that $ \psi(\bar u,\bar v,\bar z)$ is equivalent to
\[
 \widehat\psi(\bar u,\bar v,\bar z)=
 (Q^{\pth}_k\bar x,\bar y)
 [\theta_1(\bar x,\bar y,\bar z),
  \theta_2(\bar x,\bar y,\bar z),\bar u,\bar v].
\]

Fix $M,\bar b_0,\bar b_1,\bar c$.  First assume that
$\bar a=\langle a_i:i<m+k\rangle$ and
$\eta\in\{1,2\}^m$ witness
$M\models\psi[\bar b_0,\bar b_1,\bar c]$. For $r\leq m$ set
$
 \bar a_r^*=\langle a_{r+i}:i<k\rangle.
$
Then $\bar a_0^*=\bar b_0$, $\bar a_m^*=\bar b_1$, and for every
$r<m$, $\operatorname{O}_k(\bar a_r^*,\bar a_{r+1}^*)$  holds,
hence, by Definition~\ref{e62}(B)(d),
$M\models
 \theta_{\eta(r)}[\bar a_r^*,\bar a_{r+1}^*,\bar c].
$
Moreover, for every $r<m$,
\[
M\models(\exists\bar y)\theta_1(\bar a_r^*,\bar y,\bar c)
\Longleftrightarrow
 M\models(\exists y)\varphi_1
 (a_r,\ldots,a_{r+k-1},y,\bar c).
\]
Thus the successive windows and the same word $\eta$ satisfy
$(a)$--$(d)$ for $\widehat\psi$. To check $(e)$ we describe the
inverse map.

Conversely, assume
$\langle\bar d_r:r\leq m\rangle$ and $\eta$ satisfy items
$(a)$--$(d)$ of Definition~\ref{e2} for $\widehat\psi$.  By the definition of
$\theta_\ell$,   there is a unique
sequence $\langle d_i:i<m+k\rangle$ such that
$
 \bar d_r=\langle d_{r+i}:i<k\rangle
 $
for every $r\leq m$.
The reconstructed sequence satisfies $(a)$--$(d)$ of
Definition~\ref{e62} with the same word $\eta$. Thus for each $m$ the map
\[
 \langle a_i:i<m+k\rangle\longmapsto
 \langle\langle a_{r+i}:i<k\rangle:r\leq m\rangle
\]
is a bijection between the witnesses of length $m$ for $\psi$ and the
witnesses of length $m$ for $\widehat\psi$, and it preserves
$\eta$.  Consequently clause $(e)$ is preserved in both directions.
Thus
\[
 M\models\psi[\bar b_0,\bar b_1,\bar c]
 \quad\Longleftrightarrow\quad
 M\models\widehat\psi[\bar b_0,\bar b_1,\bar c],
\]
and hence  (1) follows.

\medskip
\noindent
For (2), suppose
\[
 \psi(u,v,\bar z)=
 (Q^{\pth}_1x,y)
 [\rho_1(x,y,\bar z),\rho_2(x,y,\bar z),u,v]
\]
is a formula in $\bbL(Q^{\pth}_1)$.  By the induction hypothesis we
may assume that $\rho_1,\rho_2$ are in
$\bbL(Q^{\qth}_k)$.  For $r<k$ let $\delta_r(x_0,\ldots,x_k)$ be defined as
\[
x_0\neq x_k\ \wedge
 \bigwedge_{i<k-r}x_i=x_0
\wedge\bigwedge_{k-r\leq i\leq k}x_i=x_k.
\]
Let also
$
 \varepsilon(x_0,\ldots,x_k)=\bigwedge_{i\leq k}x_i=x_0,
$
and define $\Phi_1$ and $\Phi_2$ by
\begin{itemize}
\item
\[
\begin{aligned}
 &\Phi_1(x_0,\ldots,x_k,\bar z):=\\
 &\quad\bigvee_{r<k}
 [\delta_r(x_0,\ldots,x_k)\wedge\rho_1(x_0,x_k,\bar z)]\\
 &\quad\vee[\varepsilon(x_0,\ldots,x_k)\wedge
       \rho_1(x_0,x_0,\bar z)].
\end{aligned}
\]

\item $\Phi_2(x_0,\ldots,x_k,\bar z):=
 \bigvee_{r<k}
 [\delta_r(x_0,\ldots,x_k)\wedge\rho_2(x_0,x_k,\bar z)].$
\end{itemize}
For $a\in |M|$, write $a^k$ for the constant $k$-tuple with entry
$a$. We claim that $\psi(u,v,\bar z)$ is equivalent to
\[
 \widehat\psi(u,v,\bar z)=
 (Q^{\qth}_k x_0,\ldots,x_k)
 [\Phi_1,\Phi_2,u^k,v^k].
\]
First assume that $\langle a_t:t\leq m\rangle$ and
$\eta\in\{1,2\}^m$ witness
$M\models\psi[a_0,a_m,\bar c]$.  By minimality the sequence has no
repetitions, in particular, $a_t\neq a_{t+1}$ for $t<m$.  Define $\bar d$ of length $km+k$  and $\eta^*\in\{1,2\}^{km}$
by
\begin{itemize}
\item $\bar d=\langle d_i:i<km+k\rangle$, where for $t\leq m,\ i<k$,
$
 d_{kt+i}=a_t$

\item  $\eta^*\in\{1,2\}^{km}$, where for $t<m,\ r<k$,
$
 \eta^*(kt+r)=\eta(t)$.
 \end{itemize}

Each nonstationary step from $a_t$ to $a_{t+1}$ gives $k$ successive
windows of the prescribed form. The choice $\eta^*(kt+r)=\eta(t)$
therefore gives $(a)$--$(d)$ of Definition~\ref{e62}.

To decode a walk, first consider a nonconstant window
$\langle a^{k-r},b^r\rangle$, where $a\ne b$ and $0<r<k$.
If appending $e_k$ satisfies $\delta_s$ for some $s<k$, the place
where the entries change forces $s=r$, and hence $e_k=b$.
Now let $\bar d=\langle d_i:i<n+k\rangle$ and $\nu\in\{1,2\}^n$
satisfy $(a)$--$(d)$ of Definition~\ref{e62} for $\widehat\psi$,
with initial window $a^k$ and terminal window $b^k$.
Set
\begin{itemize}
\item
$ D_i=\langle d_{i+j}:j<k\rangle\qquad(i\leq n),$

\item  $S(\bar d)=\{i<n:D_i=D_{i+1}\}.$

\item   $\bar d^{[i]}$ is obtained from $\bar d$ by deleting $d_{i+k}$,

\item  $\nu^{[i]}$ is obtained from $\nu$ by deleting $\nu(i)$.
\end{itemize}
In the last two items take $i\in S(\bar d)$. Then
$
 d_i=d_{i+1}=\cdots=d_{i+k},$
and $\nu(i)=1.$

After this deletion the initial and terminal windows are the same as
before, and each remaining step has the same source and successor as
before. In particular, its priority condition is preserved. Repeat
until there are no stationary steps. The resulting witness
$(\bar e,\mu)$ satisfies $S(\bar e)=\varnothing$ and $|\mu|\leq n$.
For $i\leq|\mu|$, put $E_i=\langle e_{i+j}:j<k\rangle$. Suppose
$E_i=c^k$ and $i<|\mu|$. Since no step is stationary, the next
window has the form $\langle c^{k-1},c'\rangle$ for some $c'\ne c$.
At each intermediate window the preceding observation forces the
next entry to be $c'$. The walk cannot end at a nonconstant window,
since its terminal window is $b^k$. Hence
$E_{i+r}=\langle c^{k-r},(c')^r\rangle$ for $0\leq r\leq k$,
and $E_{i+k}=(c')^k$.

Starting at $E_0=a^k$ and repeating this argument, we obtain a
unique $m$ and a unique sequence $\langle a_t:t\leq m\rangle$
such that $|\mu|=km$ and $e_{kt+r}=a_t$ for $t\leq m$, $r<k$.
At each intermediate step we therefore have
$E_{kt+r}=\langle a_t^{k-r},a_{t+1}^r\rangle$ for $t<m$, $r<k$.
Define
$
 \eta(t)=\mu(kt)
$
for $t<m$.  We check the priority condition.  If $\eta(t)=1$, then
by the definition of $\Phi_1$ we have
$
 M\models\rho_1(a_t,a_{t+1},\bar c),
$
and hence $\Phi_1$ holds at each of the $k$ successive windows from
$a_t^k$ to $a_{t+1}^k$.  Clause $(d)$ of Definition~\ref{e62} then
forces $\mu(kt+r)=1$ for every $r<k$.  If $\eta(t)=2$, then
$
 M\models\rho_2(a_t,a_{t+1},\bar c)
$
and the same clause says that there is no $y$ with
$M\models\rho_1(a_t,y,\bar c)$.  It follows that $\Phi_2$ holds
and $\Phi_1$ has no continuation at each of the $k$ successive
windows, so $\mu(kt+r)=2$ for every $r<k$.  Thus $m$, the sequence
$\bar a=\langle a_t:t\leq m\rangle$ and $\eta$ satisfy items
$(a)$--$(d)$ of Definition~\ref{e2} for $\psi$.

We now check uniqueness and minimality. For a unary walk $\bar a$
of length $m$ without stationary steps, write
$\operatorname{Enc}(\bar a,\eta)$ for the encoded walk of length $km$.
By the preceding argument, deleting all stationary steps from an
encoded walk between constant tuples gives the encoding of a unique
unary walk.

Suppose $\bar a$ satisfies clause $(e)$. If a different encoded
walk of length at most $km$ joins the same endpoints, delete its
stationary steps and decode. The resulting unary walk has length
at most $m$, so clause $(e)$ forces it to be $\bar a$. Its encoding
already has length $km$. Hence no stationary step was deleted, and
the proposed encoded walk was the original one.

Conversely, an encoded walk satisfying $(e)$ has no stationary step,
since deleting one gives a shorter walk. Let its decoding have length
$m$. If the decoding had a different competitor of length at most $m$,
first delete that competitor's stationary steps. Each remaining step
has the same source, so its priority condition is preserved. If a
deletion occurred, the resulting walk is shorter than $m$. Otherwise
it is still a different walk of length at most $m$. In either case
its encoding contradicts $(e)$. This argument also covers
$\rho_2$-loops, for which $\Phi_2$ has no stationary step.
Hence
\[
 M\models\psi[a,b,\bar c]
 \quad\Longleftrightarrow\quad
 M\models\widehat\psi[a,b,\bar c],
\]
which proves (2).
\end{PROOF}

The converse of Theorem~\ref{e12}(1) holds for step formulas which
already impose the required overlap.
\begin{lemma}
\label{e12a}
Suppose  $\rho_1(\bar x,\bar y,\bar z)$ and
$\rho_2(\bar x,\bar y,\bar z)$ are formulas of
$\bbL(Q^{\qth}_k)$ and, for $\ell=1,2$,
\[
 \rho_\ell(\bar x,\bar y,\bar z)
 \quad\Longrightarrow\quad
 \bigwedge_{i<k-1}y_i=x_{i+1}.
\]
Then the formula
$
 (Q^{\pth}_k\bar x,\bar y)
 [\rho_1(\bar x,\bar y,\bar z),
  \rho_2(\bar x,\bar y,\bar z),\bar u,\bar v]
$
is equivalent to a formula of $\bbL(Q^{\qth}_k)$.
\end{lemma}

\begin{PROOF}{\ref{e12a}}
For $\ell=1,2$ set
$
 \varphi_\ell(x_0,\ldots,x_k,\bar z):=
 \rho_\ell((x_0,\ldots,x_{k-1}),
           (x_1,\ldots,x_k),\bar z).
$
The overlap hypothesis fixes the first $k-1$ coordinates of each
successor. Thus choosing a successor amounts to choosing its last
entry. This correspondence preserves the existence of a first-priority
successor and the length of every admissible walk. It follows that
the given formula is equivalent to
$
 (Q^{\qth}_k x_0,\ldots,x_k)
 [\varphi_1,\varphi_2,\bar u,\bar v],
$
which completes the proof.
\end{PROOF}

We next give a direct translation into finite-variable infinitary
logic. For this logic see \cite{KV92,LT95}. The sparse convergence
claim for irrational exponents in \cite{LT95} was subsequently
identified as erroneous by Lynch \cite[\S5, footnote~3]{Lnotes}.
See also the historical discussion in \cite[\S0(B)]{Sh:1062}.
\begin{definition}
Let $\bbL^\omega_{\infty,\omega}=\bigcup_{j<\omega}\bbL^j_{\infty,\omega}$,
where $\bbL^j_{\infty,\omega}$ allows arbitrary conjunctions and
disjunctions and uses at most $j$ distinct variable symbols in a
formula. Bound variable symbols may be reused.
\end{definition}

\begin{lemma}
\label{d5b}
For every $k\geq1$,
$
 \bbL(Q^{\pth}_k)\leq\bbL^{\omega}_{\infty,\omega}.
$
\end{lemma}

\begin{PROOF}{\ref{d5b}}
We proceed by induction on formulas. To handle the path quantifier,
we express separately the existence and the uniqueness of a walk of
each fixed length. Let
\[
 \xi(\bar z,\bar a,\bar b)=
 (Q^{\pth}_k\bar x,\bar y)
 [\rho_1(\bar x,\bar y,\bar z),
  \rho_2(\bar x,\bar y,\bar z),\bar a,\bar b].
\]
By the induction hypothesis, we may replace $\rho_1,\rho_2$ by equivalent
formulas $\theta_1,\theta_2$ of
$\bbL^{\omega}_{\infty,\omega}$. Set
\[
 \Theta(\bar x,\bar y,\bar z):=
 \theta_1(\bar x,\bar y,\bar z)\vee
 \bigl(\theta_2(\bar x,\bar y,\bar z)\wedge
 \neg(\exists\bar w)\theta_1(\bar x,\bar w,\bar z)\bigr).
\]
Thus the sequences satisfying clauses \emph{(a)}--\emph{(d)} of
Definition~\ref{e2} are exactly the finite $\Theta$-walks.
For $m<\omega$ define, by induction, formulas
$P_m(\bar u,\bar v,\bar z)$ and
$U_m(\bar u,\bar v,\bar z)$ as follows:
\begin{itemize}
\item
$ P_0(\bar u,\bar v,\bar z):=(\bar u=\bar v),$

\item $U_0(\bar u,\bar v,\bar z):=(\bar u=\bar v),$

\item
 $P_{m+1}(\bar u,\bar v,\bar z):=
 (\exists\bar w)
 [\Theta(\bar u,\bar w,\bar z)\wedge
  P_m(\bar w,\bar v,\bar z)],$

\item
\[
\begin{aligned}
 &U_{m+1}(\bar u,\bar v,\bar z):=\\
 &\quad(\exists\bar w)\bigl[
 \Theta(\bar u,\bar w,\bar z)\wedge
 U_m(\bar w,\bar v,\bar z)\\
 &\qquad\wedge(\forall\bar w')\bigl[
 \Theta(\bar u,\bar w',\bar z)\wedge
 P_m(\bar w',\bar v,\bar z)\\
 &\hspace{45mm}\rightarrow\bar w'=\bar w\bigr]\bigr].
\end{aligned}
\]
\end{itemize}
Then $P_m$ says that there is a $\Theta$-walk of length $m$, and
$U_m$ says that there is exactly one such walk. Indeed, in the successor clause
for $U_{m+1}$ the universal quantifier requires every possible
first step with a length-$m$ continuation to have the same endpoint
$\bar w$. The recursive uniqueness test then applies to that
continuation. Hence, by
Definition~\ref{e2}(B)(e),
\[
 \xi(\bar z,\bar a,\bar b)
 \quad\Longleftrightarrow\quad
 \bigvee_{m<\omega}
 \left[
 U_m(\bar a,\bar b,\bar z)\wedge
 \bigwedge_{\ell<m}\neg P_\ell(\bar a,\bar b,\bar z)
 \right].
\]
For fixed $\theta_1,\theta_2$, the recursion uses only a fixed finite
set of variable symbols. At each stage we can reuse the symbols for
the intermediate tuples inside the recursive calls, after renaming
bound variables to avoid capture. The disjunction over all $m$ thus
belongs to $\bbL^\omega_{\infty,\omega}$, as required.
\end{PROOF}

Our third quantifier uses four endpoint tuples. It requires the five
path assertions listed below and compares the lengths of two of the paths.
\begin{definition}
\label{d11}
Let $k\geq 1$.  We define the quantifier $Q^{\rth}_k$ as follows.
\mn
\begin{enumerate}
\item[(A)] Syntactically, let
$\bar x=\langle x_i:i<k\rangle$ and
$\bar y=\langle y_i:i<k\rangle$, and let
$\bar x',\bar x'',\bar y',\bar y''$ be $k$-tuples of variables.
For formulas
$\psi_1(\bar x,\bar y,\bar z)$ and
$\psi_2(\bar x,\bar y,\bar z)$, set
\[
 \psi^{\rth}(\bar x',\bar x'',\bar y',\bar y'',\bar z)=
 (Q^{\rth}_k\bar x,\bar y)
 [\psi_1(\bar x,\bar y,\bar z),
  \psi_2(\bar x,\bar y,\bar z),
  \bar x',\bar x'',\bar y',\bar y''].
\]
This is a formula whose free variables are among
$\bar x',\bar x'',\bar y',\bar y'',\bar z$.
For later use put
\[
 \psi^{\pth}(\bar u,\bar v,\bar z)=
 (Q^{\pth}_k\bar x,\bar y)
 [\psi_1(\bar x,\bar y,\bar z),
  \psi_2(\bar x,\bar y,\bar z),\bar u,\bar v].
\]

\item[(B)] Semantically, let $M$ be a structure,
$\bar a',\bar a'',\bar b',\bar b''\in M^k$, and
$\bar c\in M^{|\bar z|}$.  Whenever
$
 M\models\psi^{\pth}[\bar u,\bar v,\bar c],
$
let
$
 \ell^M_{\bar\psi}(\bar u,\bar v;\bar c)
$
denote the length of the unique
$(\bar\psi,\bar c)$-$Q^{\pth}_k$-path from $\bar u$ to $\bar v$,
where $\bar\psi=\langle\psi_1,\psi_2\rangle$.
Then
\[
 M\models
 \psi^{\rth}[\bar a',\bar a'',\bar b',\bar b'',\bar c]
\]
if and only if both of the following hold.
\begin{enumerate}
\item[$(a)$] we have
\[
\begin{split}
 M\models{}&\psi^{\pth}[\bar a',\bar b'',\bar c]
 \wedge\psi^{\pth}[\bar a',\bar a'',\bar c]
 \wedge\psi^{\pth}[\bar a'',\bar b'',\bar c]\\
 &\wedge\psi^{\pth}[\bar a',\bar b',\bar c]
 \wedge\psi^{\pth}[\bar b',\bar b'',\bar c];
\end{split}
\]
\item[$(b)$]
$
 \ell^M_{\bar\psi}(\bar a',\bar a'';\bar c)
 =
 \ell^M_{\bar\psi}(\bar b',\bar b'';\bar c).
$
\end{enumerate}

\item[(C)] For a vocabulary $\tau$, the logic
$\bbL(Q^{\rth}_k)(\tau)$ is the closure of the atomic formulas under
$\neg,\wedge,(\exists x)$ and applications of $Q^{\rth}_k$ as in
clause (A).
\sn
\item[(D)] We define
$\bbL(Q^{\rth}_1,\ldots,Q^{\rth}_k)$ similarly.
\end{enumerate}
\end{definition}
The unique shortest walk from a tuple to itself has length zero. Repeating the
endpoint tuples in the length comparison therefore recovers the
original path quantifier.
\begin{lemma}
\label{d12}
For every $k\geq 1$,
$
 \bbL(Q^{\pth}_k)\leq\bbL(Q^{\rth}_k).
$
Indeed,
$
 \psi^{\pth}(\bar u,\bar v,\bar z)$
is equivalent to
$ \psi^{\rth}(\bar u,\bar u,\bar v,\bar v,\bar z).
 $
\end{lemma}
Allowing twice as many coordinates gives a translation in the other
direction. The same construction lets us recover the order of the
vertices on a selected path.
\begin{lemma}
\label{d14}
For every $k\geq1$ the following hold.
\begin{enumerate}
\item $\bbL(Q^{\rth}_k)\leq\bbL(Q^{\pth}_{2k})$.
\item For each fixed pair of step formulas from
$\bbL(Q^{\pth}_k)$, the exact range and natural strict linear order
of any resulting $Q^{\pth}_k$-path are uniformly definable in
$\bbL(Q^{\pth}_{2k})$.  Equality and strict comparison of the
lengths of any two such paths are uniformly definable in this logic
as well.
\end{enumerate}
\end{lemma}

\begin{PROOF}{\ref{d14}}
For the translation we proceed by induction on formulas. It is
enough to treat a formula of the form
\[
(Q^{\rth}_k\bar x,\bar y)
 [\psi_1(\bar x,\bar y,\bar z),
  \psi_2(\bar x,\bar y,\bar z),
  \bar x',\bar x'',\bar y',\bar y''].
\]
By the induction hypothesis,  we may suppose that the formulas
$
 \psi_1(\bar x,\bar y,\bar z)$ and
$ \psi_2(\bar x,\bar y,\bar z)
$
belong to $\bbL(Q^{\pth}_{2k})$.
Set
\[
 E_{\bar\psi}(\bar u,\bar v,\bar z):=
 \psi_1(\bar u,\bar v,\bar z)
 \vee
 \Bigl(\psi_2(\bar u,\bar v,\bar z)
 \wedge\neg(\exists\bar w)\psi_1(\bar u,\bar w,\bar z)\Bigr).
\]
By Lemma~\ref{arity}(1), all five path assertions in
Definition~\ref{d11}(B)(a) can be expressed in
$\bbL(Q^{\pth}_{2k})$.  We shall conjoin these assertions with a
formula expressing the length equality in clause (B)(b).
 Let
$\bar a',\bar a'',\bar b',\bar b''$ be the four endpoint tuples, and
assume first that
$
 \bar a'\neq\bar a''$
 and
 $
 \bar b'\neq\bar b''.
$
A state of the auxiliary graph is a pair
$(\bar u,\bar v)\in M^{2k}$.  Define
\[
\begin{split}
 \Delta((\bar u,\bar v),(\bar u',\bar v'))
 :\Longleftrightarrow{}&
 \bigl[\bar v=\bar b'\wedge\bar v'=\bar b'
       \wedge\bar u\neq\bar a''
       \wedge E_{\bar\psi}(\bar u,\bar u',\bar z)\bigr]\\
 &\vee
 \bigl[\bar u=\bar a''\wedge\bar v=\bar b'
       \wedge\bar u'=\bar a''\wedge\bar v'=\bar b''\bigr]\\
 &\vee
 \bigl[\bar u=\bar a'\wedge\bar u'=\bar a'
       \wedge\bar v\neq\bar b''
       \wedge E_{\bar\psi}(\bar v,\bar v',\bar z)\bigr]\\
 &\vee
 \bigl[\bar u=\bar a'\wedge\bar v=\bar b''
       \wedge\bar u'=\bar a''\wedge\bar v'=\bar b''\bigr].
\end{split}
\]
Let $\bot$ be any contradictory formula in the variables of two
$2k$-states, and set
\[
 \operatorname{R}(\bar a',\bar a'',\bar b',\bar b'',\bar z):=
 (Q^{\pth}_{2k}(\bar u,\bar v),(\bar u',\bar v'))
 [\Delta,\bot,
  (\bar a',\bar b'),(\bar a'',\bar b'')].
\]
Since the second step formula is contradictory, this is simply the
assertion that there is a unique shortest $\Delta$-path from
$(\bar a',\bar b')$ to $(\bar a'',\bar b'')$.

Assume now that
$
 M\models\psi^{\pth}[\bar a',\bar a'',\bar c]
 \wedge
 \psi^{\pth}[\bar b',\bar b'',\bar c].
$
Set
$
 r=\ell^M_{\bar\psi}(\bar a',\bar a'';\bar c)$
and
$ s=\ell^M_{\bar\psi}(\bar b',\bar b'';\bar c).
$
Then $r,s>0$.  We claim that
$
 M\models\operatorname{R}
 \quad\Longleftrightarrow\quad r\neq s.
$
Indeed, the unique shortest $E_{\bar\psi}$-path from $\bar a'$ to
$\bar a''$ gives a $\Delta$-path through the first corridor of length
$r+1$, and the unique shortest $E_{\bar\psi}$-path from $\bar b'$ to
$\bar b''$ gives a $\Delta$-path through the second corridor of length
$s+1$.
Conversely, take a shortest $\Delta$-path. Apart from their common
terminal state, the two parts of the construction meet only at
$(\bar a',\bar b')$. A shortest path cannot revisit this initial
state. It must therefore follow one part up to the last step. In the
first part its minimum possible length is $r+1$, realized uniquely
by the path from $\bar a'$ to $\bar a''$ followed by the final step.
In the second part the corresponding length is $s+1$, again realized
uniquely. If $r<s$ the first path is uniquely shortest, and if $s<r$
the second is uniquely shortest. If $r=s$, the two paths are
distinct and have the same minimum length. Including the cases in
which an endpoint pair is equal, we obtain the following formula for
equality of lengths.
\[
\begin{split}
 \operatorname{E}(\bar a',\bar a'',\bar b',\bar b'',\bar z)
 := {}&
 \bigl(\bar a'=\bar a''\wedge\bar b'=\bar b''\bigr)\\
 &\vee
 \bigl(\bar a'\neq\bar a''\wedge\bar b'\neq\bar b''
       \wedge\neg\operatorname{R}
       (\bar a',\bar a'',\bar b',\bar b'',\bar z)\bigr).
\end{split}
\]
We next establish the assertions about range and order.  Write
$U(\bar u,\bar v)$ for the original $Q^{\pth}_k$-assertion, with
its fixed scheme parameters suppressed, and write $E$ for its
priority relation $E_{\bar\psi}$.  The equality formula
$\operatorname{E}$ above compares lengths whenever both of the
corresponding $U$-assertions hold; it does not require the other
three path assertions from Definition~\ref{d11}(B)(a). To compare
paths for different values of the scheme parameters, use the first
parameter tuple in the first corridor and the second tuple in the
second corridor. The same proof applies, since each corridor uses
only its own step relation.

Choose two distinct $k$-tuples $\bar t_0,\bar t_1$.  For a tuple
$\bar c$ to be tested, use the following set of $2k$-states and
transition relation:
\[
\begin{split}
 V_{\bar c}(\bar u,\bar i)
   &:=(\bar i=\bar t_0)\vee
      (\bar u=\bar c\wedge\bar i=\bar t_1),\\
 E^{[\bar c]}((\bar u,\bar i),(\bar v,\bar j))
   &:=V_{\bar c}(\bar u,\bar i)\wedge
      V_{\bar c}(\bar v,\bar j)\wedge E(\bar u,\bar v).
\end{split}
\]
Thus every original state has a copy with tag $\bar t_0$, and only
$\bar c$ has a second copy.  Let
\[
\begin{split}
 T(\bar a,\bar b;\bar c,\bar t_0,\bar t_1):={}&
 (Q^{\pth}_{2k}(\bar u,\bar i),(\bar v,\bar j))\\
 & [E^{[\bar c]},\bot,
       (\bar a,\bar t_0),(\bar b,\bar t_0)].
\end{split}
\]
Suppose $U(\bar a,\bar b)$ holds and
$\bar c\notin\{\bar a,\bar b\}$.  Projection onto the first
$k$ coordinates sends every lifted walk to an $E$-walk of the same
length, and every original walk has a lift using only $\bar t_0$.
The shortest distances are therefore equal.  Every shortest lifted
walk projects to the original unique shortest path.  If $\bar c$
is absent from this path, that path has exactly one lift.  If
$\bar c$ is an internal state, it occurs exactly once, and there
are exactly two lifts, according to the tag used at this occurrence.
Consequently the formula
\[
\begin{split}
 I_{\bar a,\bar b}(\bar c):={}&U(\bar a,\bar b)\wedge
 \bigl[\bar c=\bar a\vee\bar c=\bar b\\
 &\vee(\exists\bar t_0,\bar t_1)
   (\bar t_0\ne\bar t_1\wedge
     \neg T(\bar a,\bar b;\bar c,\bar t_0,\bar t_1))\bigr]
\end{split}
\]
defines the set of states on the selected path. Indeed, $U(\bar a,\bar b)$
ensures that a lift exists, so failure of the lifted uniqueness test
means that there are two shortest lifts. In a one-element structure
the endpoint clauses give the singleton range.

Every prefix of a unique shortest path is itself the unique
shortest path between its endpoints.  A shorter prefix, or a
different prefix of the same length, concatenated with the original
suffix would contradict shortestness or uniqueness.  It follows
that
\[
\begin{split}
 \bar c<_{\bar a,\bar b}\bar d:={}&
 I_{\bar a,\bar b}(\bar c)\wedge I_{\bar a,\bar b}(\bar d)\\
 &\wedge\bar c\ne\bar d\wedge I_{\bar a,\bar d}(\bar c)
\end{split}
\]
defines the natural strict linear order of the selected path.

Finally, under $U(\bar a,\bar b)\wedge U(\bar c,\bar d)$, strict
comparison of the two lengths is defined by
\[
 (\exists\bar x)\bigl[
 I_{\bar c,\bar d}(\bar x)\wedge\bar x\ne\bar d\wedge
 \operatorname{E}(\bar a,\bar b,\bar c,\bar x,\bar z)\bigr].
\]
Indeed, this says that the first path has the length of a proper
prefix of the second path.  All these formulas belong to
$\bbL(Q^{\pth}_{2k})$, by Lemma~\ref{arity}(1).

To finish the translation, conjoin $\operatorname{E}$ with the five
path assertions of Definition~\ref{d11}(B)(a). By Lemma~\ref{arity}(1)
each conjunct belongs to $\bbL(Q^{\pth}_{2k})$. This completes the
induction.
\end{PROOF}

\begin{corollary}
\label{d15}
For every $k\geq1$,
$
 \bbL(Q^{\rth}_k)\leq\bbL_{\LFP}.
$
\end{corollary}

\begin{PROOF}{\ref{d15}}
By Lemma~\ref{d14},
$\bbL(Q^{\rth}_k)\leq\bbL(Q^{\pth}_{2k})$, and by
Theorem~\ref{e52}, $\bbL(Q^{\pth}_{2k})\leq\bbL_{\LFP}$.
\end{PROOF}


\section{The \texorpdfstring{$0$--$1$}{0--1} law for path logics} \label{4}
We first consider the dense random graph. The proof uses a uniform
bound on the lengths of unary paths for each fixed pair of step
formulas. We then describe the corresponding hypothesis for the
sparse directed models of type~\emph{(B)}.
\begin{theorem}
\label{d5}
Let $G_n=G_{n,1/2}$ be the binomial random graph.  Then
$\bbL(Q^{\pth}_1)$ satisfies the $0$--$1$ law on $(G_n)_{n<\omega}$, i.e.,
 for every sentence $\sigma\in\bbL(Q^{\pth}_1)$,
\[
 \lim_{n\to\infty}\Prob(G_n\models\sigma)\in\{0,1\}.
\]
\end{theorem}
\begin{remark}
\label{d5a}
For $p=1/2$ the $0$--$1$ law also follows from Lemma~\ref{d5b}
and the theorem of Kolaitis and Vardi \cite{KV92}. The direct proof
below gives a bound on the length of unary paths. For any fixed
$p\in(0,1)$ it gives the same conclusion for $G_{n,p}$.
In the proof below the probability of meeting an adjacency
prescription on disjoint sets $U,V$ is then
$p^{|U|}(1-p)^{|V|}$. When $|U|+|V|\leq r_0$, this is bounded away
from zero in terms of $r_0$ and $p$ alone.
\end{remark}
\begin{PROOF}{\ref{d5}}
For $r<\omega$, say that a finite graph $G$ satisfies
$\operatorname{Ext}(r)$ if for any disjoint $U,V\subseteq |G|$ with
$|U|+|V|\leq r$ there are at least $r$ vertices
$w\in |G|\setminus(U\cup V)$ such that
\[
 (\forall u\in U)\,E(w,u)
 \qquad\text{and}\qquad
 (\forall v\in V)\,\neg E(w,v).
\]
We will deduce the $0$--$1$ law from the following elimination statement.
\mn
\begin{enumerate}
\item[$(\ast)$]
For every formula
$\psi(\bar x)\in\bbL(Q^{\pth}_1)$, there are
$r_\psi<\omega$ and a first-order graph formula
$\psi^{\rm fo}(\bar x)$ such that, for every finite graph $G$
satisfying $\operatorname{Ext}(r_\psi)$ and every tuple
$\bar a$ in $G$ of length ${|\bar x|}$,
\[
 G\models\psi[\bar a]
 \quad\Longleftrightarrow\quad
 G\models\psi^{\rm fo}[\bar a].
\]
\end{enumerate}

We first show that for every first-order  formula $\chi(\bar x)$ in the language of graphs, there are
$r_\chi<\omega$ and a quantifier-free graph formula
$\chi^{\rm qf}(\bar x)$ such that
\[
 G\models(\forall\bar x)
 \bigl(\chi(\bar x)\leftrightarrow\chi^{\rm qf}(\bar x)\bigr)
\]
for every finite graph $G$ satisfying
$\operatorname{Ext}(r_\chi)$.
We argue by induction on $\chi$. For the existential step, write
$\chi(\bar x)=(\exists y)\rho(y,\bar x)$ with $\rho$ quantifier-free
by induction. Take a disjunctive normal form for $\rho$. In each
disjunct we may split into the cases where $y$ equals an entry of
$\bar x$ and the case where it is distinct from every entry. In the
first cases, substitute that entry for $y$. In the last case, use
symmetry and irreflexivity of the edge relation. The remaining
conditions on $y$ prescribe adjacency or nonadjacency to entries of
$\bar x$. Their consistency is a quantifier-free condition on the
equality pattern of $\bar x$. Whenever it holds,
$\operatorname{Ext}(r)$ supplies a witness for $r>|\bar x|$.
Taking the disjunction proves the assertion, after increasing $r$
to include the bound from the induction hypothesis.

Fix quantifier-free step formulas $\theta_1(x,y,\bar z)$ and
$\theta_2(x,y,\bar z)$. We will find $B$ and $r$, depending only on
these formulas, such that in every graph satisfying
$\operatorname{Ext}(r)$ each reachable pair is joined by an
admissible walk of length at most $B$. This suffices to bound the
length of every unique shortest path for the two formulas.
To see this, let
$r_0<\omega$ and the quantifier-free formula $\gamma(x,\bar z)$ be such
that, on every graph satisfying $\operatorname{Ext}(r_0)$,
\[
 \gamma(x,\bar z)
 \quad\Longleftrightarrow\quad
 (\exists w)\theta_1(x,w,\bar z).
\]
On such graphs the priority relation from Definition~\ref{e2}
is therefore given by the quantifier-free formula
\[
 \Theta(x,y,\bar z):=
 \theta_1(x,y,\bar z)\vee
 \bigl(\theta_2(x,y,\bar z)\wedge\neg\gamma(x,\bar z)\bigr).
\]
By Definition~\ref{e2}(B)(e), the quantifier tests for a unique
shortest $\Theta$-walk. Fix endpoints $a,b$ and parameters $\bar c$,
and put $D=\{a,b\}\cup\operatorname{rng}(\bar c)$. A complete
quantifier-free $1$-type over $D$ has one of the following forms.
\begin{itemize}
\item It specifies $x=d$ for some $d\in D$.
\item It specifies $x\ne d$ for every $d\in D$ and gives the
adjacency of $x$ to each member of $D$.
\end{itemize}
Put $t=|\bar z|+2$. Since $|D|\leq t$, there are at most $t$ types
of the first form and $2^t$ of the second. Take $B=t+2^t-1$ and
$r=\max\{r_0,t+1\}$.
Assume that $G$ satisfies $\operatorname{Ext}(r)$.

Suppose $a\ne b$ and there is a $\Theta$-walk from $a$ to $b$. Choose a
sequence $\langle p_i:i\leq s\rangle$ with $s$ least possible such that
$p_0$ is the type of $a$, $p_s$ is the type of $b$, and for each
$i<s$ there are distinct vertices $u_i,v_i$ realizing $p_i,p_{i+1}$,
respectively, with $G\models\Theta[u_i,v_i,\bar c]$. Such a sequence
exists by taking the types of the vertices of a shortest
$\Theta$-walk, which has no repeated vertices. If $p_i=p_j$ for
$i<j\leq s$, delete $p_{i+1},\ldots,p_j$. When $j<s$, the witnesses
$u_j,v_j$ work for the new consecutive pair $p_i,p_{j+1}$. When
$j=s$, the last type is still that of $b$. In either case we obtain
a shorter sequence with the same properties, a contradiction.
Thus the types are pairwise distinct and $s\leq B$.

We now choose realizations of $p_0,\ldots,p_s$ in order. A type of
the first form has a unique realization in $D$. For a type of the
second form, prescribe its adjacency to the members of $D$. If the
preceding vertex is also outside $D$, prescribe the edge to that
vertex to agree with the edge between $u_{i-1}$ and $v_{i-1}$. These
prescriptions involve at most $t+1$ vertices, so $\operatorname{Ext}(r)$
gives a realization. The vertices we choose are distinct because the
types are distinct. When one of two successive vertices belongs to
$D$, their adjacency is already determined by their types over $D$.
Thus each successive pair has the same atomic diagram over $D$ as
its pair of witnesses. Since $\Theta$ is quantifier-free, we have
constructed a $\Theta$-path from $a$ to $b$ of length $s$.

If $a=b$, the walk of length zero suffices. Thus the same bound $B$
works for all reachable pairs.

We now prove $(\ast)$ by induction on $\psi$. The first-order
formation rules preserve the assertion. For the path quantifier, let
\[
 \xi(\bar z,a,b)=
 (Q^{\pth}_1x,y)
 [\rho_1(x,y,\bar z),\rho_2(x,y,\bar z),a,b].
\]
By the induction hypothesis, we can assume that each $\rho_i$ is equivalent to a first-order formula.
On graphs satisfying a sufficiently strong extension property, the
elimination argument above gives quantifier-free equivalents
$\theta_i(x,y,\bar z)$ for both step formulas. Let $\Theta$ be their
priority relation and take the corresponding bound $B$. For each
$m<\omega$ write
\[
 \operatorname{Walk}_m(\bar u;a,b,\bar z):=
 u_0=a\wedge u_m=b\wedge
 \bigwedge_{i<m}\Theta(u_i,u_{i+1},\bar z).
\]
Then define $\operatorname{U}_m(a,b,\bar z)$ by
\[
 \begin{split}
 (\exists u_0\ldots u_m)\bigg[&
 \operatorname{Walk}_m(\bar u;a,b,\bar z)\\
 &\wedge
 \bigwedge_{\ell<m}
 \neg(\exists v_0\ldots v_\ell)
 \operatorname{Walk}_\ell(\bar v;a,b,\bar z)\\
 &\wedge
 (\forall v_0\ldots v_m)
 \left(
   \operatorname{Walk}_m(\bar v;a,b,\bar z)
   \rightarrow
   \bigwedge_{i\leq m}v_i=u_i
 \right)
 \bigg].
 \end{split}
\]
Thus $\operatorname{U}_m$ asserts that a walk of length $m$ exists,
no shorter walk exists, and all walks of length $m$ agree at every
position. On graphs satisfying the chosen extension property we obtain
\[
 \xi(\bar z,a,b)
 \quad\Longleftrightarrow\quad
 \bigvee_{m\leq B}\operatorname{U}_m(a,b,\bar z).
\]
The finite disjunction is first-order, which proves $(\ast)$.

Apply $(\ast)$ to $\sigma$ and then apply first-order quantifier
elimination. For some $r_0$, the resulting quantifier-free sentence
agrees with $\sigma$ on all graphs satisfying $\operatorname{Ext}(r_0)$.
Allowing the truth constants $\top,\bot$ as usual, a
quantifier-free sentence in the graph vocabulary has a fixed truth
value, so there is $\varepsilon_\sigma\in\{0,1\}$ such that
\[
 G\models\operatorname{Ext}(r_0)
 \quad\Longrightarrow\quad
 \TV(G\models\sigma)=\varepsilon_\sigma.
\]

It remains to show that $G_{n,1/2}$ satisfies
$\operatorname{Ext}(r_0)$ with high probability. Fix disjoint
$U,V\subseteq[n]$ with $t=|U|+|V|\leq r_0$. Let $N_{U,V}$ count
the vertices outside $U\cup V$ adjacent to every vertex of $U$ and
to no vertex of $V$. Then
$
 N_{U,V}\sim\operatorname{Bin}(n-t,2^{-t}),$
and hence
\[
 \mathbb E(N_{U,V})=(n-t)2^{-t}
 \geq(n-r_0)2^{-r_0}.
\]
For all sufficiently large $n$, the right-hand side is linear in $n$
and exceeds $2r_0$.  Thus by Chernoff's inequality, there is a constant
$c=c(r_0)>0$ such that
\[
 \Prob(N_{U,V}<r_0)\leq e^{-cn}.
\]
There are at most
\[
 \sum_{t\leq r_0}2^t\binom nt=O(n^{r_0})
\]
ordered disjoint pairs $(U,V)$ with $|U|+|V|\leq r_0$, thus
\[
 \Prob\bigl(G_{n,1/2}\not\models\operatorname{Ext}(r_0)\bigr)
 =o(1).
\]
It follows that
\[
 \Prob(G_{n,1/2}\models\sigma)
 \longrightarrow\varepsilon_\sigma\in\{0,1\}.
\]
The theorem follows.
\end{PROOF}

For the directed structures of type~\emph{(B)}, we first bound
distances for the particular step formulas $R_1(x,y)$ and $R_2(x,y)$.
\begin{claim}
\label{d5d-basic}
Assume that we are in Case~\emph{(B)}, and let $\vartheta$ be the formula
\[
 \vartheta(x,y)=
 R_1(x,y)\vee
 \bigl(R_2(x,y)\wedge\neg(\exists z)R_1(x,z)\bigr).
\]
Then there is $B<\omega$, depending only on $\alpha_1,\alpha_2$, such
that with high probability every ordered pair is joined by a directed
$\vartheta$-path of length at most $B$. On this event the
$\vartheta$-digraph is strongly connected, its directed diameter is
at most $B$, and every $Q^{\pth}_1$-path for
$\langle R_1(x,y),R_2(x,y)\rangle$ has length at most $B$.
\end{claim}

\begin{PROOF}{\ref{d5d-basic}}
Let
$
 D_n=\{a\in[n]:(\exists b)R_1(a,b)\},$
and $C_n=[n]\setminus D_n.
$
Then
\[
 \Prob(a\in D_n)
 =1-(1-n^{-(1+\alpha_1)})^{n-1}
 \leq n^{-\alpha_1},
\]
and hence
$
 \mathbb E(|D_n|)\leq n^{1-\alpha_1}.
$
Thus by Markov's inequality,
\[
 \Prob\bigl(|D_n|>n^{1-\alpha_1/2}\bigr)\longrightarrow0.
\]

Let $L<\omega$ be such that $L\alpha_1>1$.  The expected number of
simple directed $R_1$-paths of length $L$ is at most
\[
 n^{L+1}\bigl(n^{-(1+\alpha_1)}\bigr)^L
 =n^{1-L\alpha_1}=o(1).
\]
Hence with high probability there is no simple directed $R_1$-path
of length $L$.

Moreover, put $q_n=n^{-\alpha_1}$.  The expected number of simple
 directed $R_1$-cycles is at most
\[
 \sum_{\ell=2}^{n}\frac{(n)_\ell}{\ell}
       n^{-\ell(1+\alpha_1)}
 \leq\sum_{\ell=2}^{\infty}q_n^\ell
 =\frac{q_n^2}{1-q_n}=o(1).
\]
Thus, with probability tending to one, the $R_1$-digraph is also
acyclic.  Every maximal $R_1$-path then ends at a vertex of $C_n$.

We next show that with high probability every $u\in C_n$ can reach
every $v\in[n]$ by an $R_2$-path whose internal vertices lie in
$C_n$ and whose length is at most a constant $r$ depending only on
$\alpha_2$. Each step of such a path is a permitted $\vartheta$-step.
To this end, let $s<\omega$ be sufficiently large and then choose
$\delta$ such that
$
 \frac1{2s}<\delta<
 \min\left\{\alpha_2,\frac{1-\alpha_2}{s-1}\right\}.
$
This is possible since $\alpha_2<1/4$.  Set
$\varepsilon=\alpha_2-\delta$ and
$
 \beta=s\delta>\frac12.
$
Then $(s-1)\delta+\alpha_2<1$. Condition on a realization of $R_1$
for which $|D_n|\leq n^{1-\alpha_1/2}$. Thus $|C_n|=n-o(n)$, and
the $R_2$-edges retain their independent distributions. Fix distinct
$u\in C_n$ and $v\in[n]$. Using only $R_1$ and the endpoints, choose
disjoint sets $A_1,\ldots,A_s,B_1,\ldots,B_s$ in
$C_n\setminus\{u,v\}$, each of size at least $n/(3s)$.

Starting from $u$, expose the $R_2$-edges from the current set of
vertices to $A_i$ at step $i$. Put $N_0=1$ and
$N_i=\lceil n^{i\delta}\rceil$ for $1\leq i\leq s$. If we reach
at least $N_i$ vertices, retain $N_i$ of them by a fixed rule.
Otherwise the construction fails. Thus, conditional on success up to
step $i-1$, the current set has size $N=N_{i-1}$. Since
$\beta=s\delta<1-\alpha_2+\delta<1$, each layer is large enough to
contain the required number of vertices for all sufficiently large $n$.
For $i\leq s$,
\[
 Nn^{-1+\alpha_2}
 \leq(1+o(1))n^{(s-1)\delta-1+\alpha_2}=o(1).
\]

Every point of that layer is reached with probability
$
 1-(1-n^{-1+\alpha_2})^N
 \geq \frac12Nn^{-1+\alpha_2}
$
for all sufficiently large $n$. Conditional on the preceding steps,
these events are independent for distinct vertices of the layer.
Hence the number reached has mean at least
$N_{i-1}n^{\alpha_2}/(6s)$. Its ratio to $N_i$ tends to infinity
because $\delta<\alpha_2$. By Chernoff's inequality the conditional
probability of failure is at most $\exp(-n^c)$ for some fixed $c>0$.
The same construction, retaining $N_i$ vertices at stage $i$ and
exposing edges backwards from $v$ through $B_1,\ldots,B_s$, gives
a set of at least $n^\beta$ vertices of $C_n$ from which $v$ is
reachable by an $R_2$-path of length $s$. All these exposed edges
are distinct from the forward-exploration edges.

The edges from the last forward frontier to the last backward
frontier have not yet been exposed. The probability that there is no such edge is at
most
\[
 (1-n^{-1+\alpha_2})^{n^{2\beta}}
 \leq
 \exp\bigl(-n^{2\beta+\alpha_2-1}\bigr)=o(n^{-2}).
\]
An edge between these two sets completes a path of length $r=2s+1$.
For each fixed pair of distinct endpoints, the conditional probability
that the construction fails is at most
\[
2s\exp(-n^c)+\exp(-n^{2\beta+\alpha_2-1})=o(n^{-2}).
\]
A union bound over at most $n^2$ pairs and then averaging over
$R_1$ gives the simultaneous assertion. The case $u=v$ uses the
zero-length path.

Now fix arbitrary vertices $a,b$.  On the simultaneous event just
proved, take a maximal $R_1$-path starting at $a$.  Acyclicity ensures
that its last vertex $u$ has no $R_1$-successor, so $u\in C_n$.
The path has length less than $L$, since there is no simple
$R_1$-path of length $L$.  Each of its edges is a
$\vartheta$-edge.

The preceding argument gives an $R_2$-path from $u$ to $b$ of length
at most $r$, with all internal vertices in $C_n$.  All its edges
are $\vartheta$-edges, since their initial vertices have no
$R_1$-successor.  Concatenation gives a $\vartheta$-walk from $a$
to $b$ of length less than $L+r$.  Deleting repetitions gives a
path no longer than this walk.  Hence every ordered pair is
reachable and the directed diameter is less than $L+r$.
Taking $B=L+r$ proves the claim.
\end{PROOF}
For the full logic we need a bound for every pair of first-order
step formulas, uniformly in the endpoints and the parameters.
\begin{theorem}
\label{d5d-reduction}
Let $k\geq1$. Assume that the random structures $G_{n;\bar\alpha}$
satisfy the following condition.

\begin{itemize}
\item[$(*):$] Let $\theta_1,\theta_2$ be first-order step formulas
in variables $\bar x,\bar y,\bar z$, where $1\leq|\bar x|=|\bar y|\leq k$.
There is a bound $B=B_{\theta_1,\theta_2}<\omega$ such that the
following holds with high probability. For every parameter tuple
$\bar c$ and every pair of endpoints, if there is a unique shortest
walk for the priority relation of $\theta_1,\theta_2$ with parameters
$\bar c$, then its length is at most $B$.
\end{itemize}
If first-order logic satisfies the $0$--$1$ law on
$(G_{n;\bar\alpha})_{n<\omega}$, then so does $\bbL(Q^{\pth}_k)$.
\end{theorem}
\begin{PROOF}{\ref{d5d-reduction}}
We prove by induction on formulas that
for every $\psi(\bar x)\in\bbL(Q^{\pth}_k)$, there is a first-order
formula $\psi^{\rm fo}(\bar x)$ such that
\[
 \Prob\bigl((\forall\bar a)
 [G_{n;\bar\alpha}\models\psi[\bar a]
 \leftrightarrow
 G_{n;\bar\alpha}\models\psi^{\rm fo}[\bar a]]\bigr)
 \longrightarrow1.
\]
It suffices to consider the case
$
 (Q^{\pth}_j\bar x,\bar y)
 [\rho_1(\bar x,\bar y,\bar z),
  \rho_2(\bar x,\bar y,\bar z),\bar a,\bar b],$
  where
$j\leq k.$
By the induction hypothesis, on an event whose probability goes to one, the two step
formulas $\rho_1$ and $\rho_2$ are equivalent to
first-order formulas $\theta_1,\theta_2$.  Then
by $(*)$, there is  a bound $B$ for every relevant unique shortest path.
It follows that the above formula is
equivalent to the  first-order disjunction
\[
 \bigvee_{m\leq B}
 \left[
 U_m(\bar a,\bar b,\bar z)\wedge
 \bigwedge_{\ell<m}\neg P_\ell(\bar a,\bar b,\bar z)
 \right].
\]
Here $P_m,U_m$ are the formulas from the proof of Lemma~\ref{d5b},
formed using the first-order priority relation for $\theta_1,\theta_2$.
The equivalence holds simultaneously for all assignments. It is
therefore preserved under first-order quantification. In particular,
for a sentence $\sigma$ the probability that $\sigma$ and
$\sigma^{\rm fo}$ differ is $o(1)$. The first-order $0$--$1$ law
now gives the asserted limit.
\end{PROOF}


\section{The failure of the \texorpdfstring{$0$--$1$}{0--1} law for path logics}
\label{failure-section}
Shelah \cite{Sh:1062} proved that the convergence law fails for least fixed-point logic on sparse random graphs of type (A) with irrational exponent, and established a stronger interpretation result for the  structures of type (B). In this section we obtain corresponding failures for the logic \(L(Q^{\mathrm{pth}}_2)\). Our arguments construct long unique shortest paths on pairs of vertices and use them to interpret finite linear orders. For type (A) we assume that the exponent is quadratic irrational, for type (B) we transfer the construction through a first-order definable induced random graph.

We now turn to sparse graphs with a quadratic irrational exponent.
The following theorem gives the failure of convergence already for
paths on pairs.
\begin{theorem}
\label{quadratic-failure}
Let $\alpha\in(0,1)$ be quadratic irrational and put
$G_n=G_{n,p_n}$, where $p_n\asymp n^{-\alpha}$.  Then there is a sentence
$\sigma\in\bbL(Q^{\pth}_2)$ such that
\[
 \liminf_{n\to\infty}\Prob(G_n\models\sigma)=0
 \quad\text{and}\quad
 \limsup_{n\to\infty}\Prob(G_n\models\sigma)=1.
\]
\end{theorem}

To prove Theorem~\ref{quadratic-failure}, we will construct two
definable sets of vertices and a step relation on their product.
A long unique shortest path in the product will give a finite
linear order on its first coordinates. We begin with the counting
estimates needed for the construction.

For $S\subseteq|H|$ in a finite graph $H$, write $e_H(S)$ for the
number of edges of the induced graph $H[S]$. Its \emph{predimension}
is $\delta_H(S)=|S|-\alpha e_H(S)$. We omit $H$ when it is clear
from the context.

\begin{lemma}
\label{minimal-negative-gadget}
Assume that $\alpha\in(0,1)$ is irrational.  For $\eta>0$ and
$h\in\{1,2\}$, there is a finite graph $F$ with an independent set
$A$ of $h$ distinguished vertices such that
\begin{equation}
\label{negative-gadget-dimension}
\begin{gathered}
 \delta_F(|F|)=h-\gamma,\qquad 0<\gamma<\eta,\\
 \delta_F(S)\geq|S\cap A|\qquad(S\subsetneq|F|).
\end{gathered}
\end{equation}
One of the distinguished vertices, $r$, is the unique vertex of
maximum degree in $F$, of degree at least three.  If $A=\{r,z\}$,
then $F-z$ is $2$-connected, $r$ is its unique vertex of maximum
degree, of degree at least three, and $z$ has a neighbor outside $A$.
\end{lemma}

\begin{PROOF}{\ref{minimal-negative-gadget}}
We use the path construction for minimally negative extensions in
\cite[Lemmas~4.1 and~6.7]{L07}. We specify the neighbors of the
path vertices so that the distinguished vertex $r$ can later be
recognized by its degree. Let $B$ be an independent set of size
$b_0=\lceil1/\alpha\rceil+2$ containing $A$, and put
$\epsilon_j=\alpha\lceil j/\alpha\rceil-j$ for $j\geq1$.
The fractional parts of $j/\alpha$ are dense, so these positive
numbers take arbitrarily small values. Taking successive record
minima gives arbitrarily large $p$ such that
\[
 0<\epsilon_p<\min\{\eta,\alpha\},\qquad
 \epsilon_p<\epsilon_j\quad(1\leq j<p).
\]
Take such a $p$, sufficiently large for the degree requirements
below.  Put $q_j=\lfloor j/\alpha\rfloor$ for $1\leq j<p$ and
$q_p=\lceil p/\alpha\rceil$.  Add a path
$\langle c_j:1\leq j\leq p\rangle$ over $B$.  Join $c_1$ to
$q_1$ vertices of $B$ and $c_j$ to $q_j-q_{j-1}-1$ vertices of $B$
for $2\leq j\leq p$.  Each number is between $0$ and $b_0-2$,
and both ends of the path have a neighbor in $B$.

Let $s$ be the number of path vertices with a neighbor in $B$.  The
sum of the numbers of neighbors in $B$ is $q_p-(p-1)$, so
$s\to\infty$ as $p\to\infty$.  Reserve $b_0-1$ internal path
vertices with neighbors in $B$ to give every member of
$B\setminus\{r\}$ a neighbor; at these reserved vertices choose all
neighbors in $B\setminus\{r\}$.  At each remaining path vertex
with neighbors in $B$, include $r$ and choose the other neighbors
successively from a cyclic listing of $B\setminus\{r\}$, using
distinct vertices in each group.  In particular, both path ends are
adjacent to $r$.  The degree of $r$ into the path is at least
$s-(b_0-1)$, whereas that of any other member of $B$ is at most
$
 \frac{s(b_0-3)}{b_0-1}+b_0.
$
For large enough $p$, the degree of $r$ exceeds all these degrees
and exceeds $b_0+2$.

Put $d_j=j-\alpha q_j$. The relative predimension of the first $j$
path vertices over $B$ is $d_j$. For $j<p$ we have $0<d_j<\alpha$,
and for $j=p$ we have $d_p=-\epsilon_p$. If $1\leq i<j\leq p$,
the interval $c_{i+1},\ldots,c_j$ contributes $d_j-d_i+\alpha$
over $B$, since the edge from $c_i$ to $c_{i+1}$ is omitted. This
is positive for $j<p$. For $j=p$ it equals
$\epsilon_i-\epsilon_p>0$. Decomposing a proper subset of the
path into intervals, one of which may start at $c_1$, gives a
nonnegative contribution. If some vertex of $B$ is omitted, even
the full path contributes at least $\alpha-\epsilon_p>0$ over the
remaining vertices of $B$, since each vertex of $B$ has a neighbor
on the path.

Take $k=\lfloor(b_0-h)/\epsilon_p\rfloor+1\geq2$ copies of this
path over the same $B$, with no edges between copies, to obtain
$F$.  Then
\[
 \delta_F(|F|)=b_0-k\epsilon_p=h-\gamma,
 \qquad 0<\gamma\leq\epsilon_p<\eta.
\]
If a proper subset contains $B$, it contains at most $k-1$ full
paths, so its predimension is at least
$b_0-(k-1)\epsilon_p\geq h$. If it omits a vertex of $B$, its
predimension is at least the number of vertices of $B$ which it
contains. This proves \eqref{negative-gadget-dimension}.

If $A=\{r,z\}$, deleting a vertex of $B\setminus\{z\}$ from
$F-z$ leaves every remaining vertex of $B$ joined to every full
path.  On deleting a path vertex, an intact path still joins
$B\setminus\{z\}$, and every nonempty remaining segment of the
affected path has an end adjacent to $r$.  Thus $F-z$ is
$2$-connected.  The degree estimates give the assertions about $r$
in both $F$ and $F-z$; path vertices have degree at most $b_0$.
The neighbor choices give the assertion about $z$.
\end{PROOF}
The patterns used below grow with $n$. We record the dependence of
the usual overlap estimates on the size of the pattern.
\begin{lemma}
\label{growing-pattern-counts}
Let $0<\alpha<1$ and $G_n=G_{n,p_n}$, where $p_n\asymp n^{-\alpha}$.
Let $H=H_n$ have $O(m)$ vertices and edges, where $m=m(n)\geq1$ and
$m\log(m+1)=o(\log n)$.  Fix $Z\subseteq|H|$ of bounded size and
an injection of $Z$ into $[n]$.  All probabilities and expectations
are conditional on this injection being an induced embedding of
$H[Z]$.  The bounds below are uniform when $p_n n^\alpha$
stays between fixed positive constants.
\begin{enumerate}
\item If, for a constant $\epsilon>0$,
\[
 \delta_H(S\cup Z)-\delta_H(Z)\geq\epsilon
 \qquad(\varnothing\ne S\subseteq|H|\setminus Z),
\]
then the number $X$ of induced embeddings of $H$ over $Z$ into a
fixed set of at least $n/\log n$ vertices containing the image of
$Z$ satisfies
$\operatorname{Var}(X)/(\mathbb EX)^2\leq n^{-\epsilon+o(1)}$.
\item Suppose there is a constant $\epsilon>0$ such that, for the
given $Z\subseteq A\subseteq|H|$, we have
$\delta_H(S)\geq\delta_H(|H|)+\epsilon$ whenever
$A\subseteq S\subsetneq|H|$.  Conditional on any fixed induced
embedding of $H$ into $G_n$, the probability that a second induced
embedding agrees on $A$ and has a different image is at most
$n^{-\epsilon+o(1)}$.
\end{enumerate}
\end{lemma}

\begin{PROOF}{\ref{growing-pattern-counts}}
(1) Write $v=\|H\|-|Z|$, and let $M$ be the number of available
vertices outside the fixed image of $Z$.  Embeddings with disjoint
images off $Z$ are independent under the conditioning.  For two
embeddings let $S$ be the set of non-root vertices of the second
whose images lie in the first image off $Z$.  For $S\ne\varnothing$,
the number of pairs for this $S$ is at most
$M^{2v-|S|}(v+|Z|)^{|S|}$.  At most
$e_H(S\cup Z)-e_H(Z)$ required edges outside the prescribed graph
are shared.  Shared nonedges contribute at most
$(1-p_n)^{-O(m^2)}=1+o(1)$.  Since $(M)_v\sim M^v$, the
contribution to $\operatorname{Var}(X)/(\mathbb EX)^2$ is bounded
by the sum, over nonempty $S$, of
\[
 (1+o(1))(v+|Z|)^{|S|}M^{-|S|}
       p_n^{-(e_H(S\cup Z)-e_H(Z))}.
\]
We have $m\log\log n=o(\log n)$. Indeed, this is immediate for
$m<\sqrt{\log n}$, and for larger $m$ we use
$\log m\geq\tfrac12\log\log n$. Since $M\geq n/\log n-O(1)$,
it follows that $M^{-|S|}\leq n^{-|S|+o(1)}$ uniformly in $S$.
The factors arising from the choice of overlaps and subsets, and
from replacing $p_n$ by $n^{-\alpha}$ in $O(m)$ edge factors, are
all $n^{o(1)}$. The exponent in the last display is thus at most
$-\epsilon+o(1)$ by the relative predimension hypothesis.

(2) Let $f$ be the fixed embedding and let $S$ be the preimage of
$f(H)$ under a competitor.  Then $A\subseteq S\subsetneq|H|$.
There are at most $\|H\|^{|S|}n^{\|H\|-|S|}$ possible maps for
this $S$.  They require $e_H(|H|)-e_H(S)$ edges outside the
conditioned graph.  For a fixed $S$, multiplying the map count by the edge probability
gives at most
$n^{\delta_H(|H|)-\delta_H(S)+o(1)}\leq n^{-\epsilon+o(1)}$.
The remaining factors, including the sum over at most $2^{\|H\|}$
sets $S$, are bounded by $\exp(O(m\log(m+1)))=n^{o(1)}$.
\end{PROOF}
The next lemma is where we use the assumption that $\alpha$ is
quadratic. It gives two sets of step weights whose sums are fixed
negative multiples of each other.
\begin{lemma}
\label{quadratic-balanced-weights}
Let $\alpha$ be quadratic irrational and let $u,\gamma$ be linearly
independent over $\bbQ$ in $\bbQ(\alpha)$, with $0<u<\gamma$.
There is $\lambda>0$ such that, for every $\eta>0$, there are
integers $\ell_i^s\geq2$ and $0\leq k_i^s<\ell_i^s$, for
$i\in\{1,2\}$ and $s\in\{+,-\}$, such that, putting
$w_i^s=\ell_i^su-k_i^s\gamma$, we have
\begin{equation}
\label{opposite-weights}
 0<w_1^+<\eta,\qquad -\eta<w_1^-<0,\qquad
 w_2^s=-\lambda w_1^s.
\end{equation}
\end{lemma}

\begin{PROOF}{\ref{quadratic-balanced-weights}}
Write $x'$ for the conjugate of $x\in\bbQ(\alpha)$. Choose a
rational $q$ strictly between $\alpha$ and $\alpha'$. Taking
$\lambda$ to be either $\alpha-q$ or $q-\alpha$, we obtain
$\lambda>0$ and $\lambda'<0$. Let $M$ be a positive integer
clearing all denominators in the matrix of multiplication by
$-\lambda$ in the basis $u,\gamma$.
Density of the fractional parts of multiples of $u/\gamma$ gives,
among multiples $\ell_1,k_1$ of $M$, arbitrarily large $\ell_1$
with $w=\ell_1u-k_1\gamma$ in $(0,\eta)$, and arbitrarily large
$\ell_1$ with $w\in(-\eta,0)$.  Write
$-\lambda w=\ell_2u-k_2\gamma$ with integral coefficients.  We
have
\[
 w'=\ell_1(u'-u\gamma'/\gamma)+(\gamma'/\gamma)w.
\]
The coefficient of $\ell_1$ is nonzero because $u/\gamma$ is
irrational.  Applying the same identity to $-\lambda w$ gives
$\ell_2=-\lambda'\ell_1+O(1)$ for bounded $w$.  Thus both
$\ell_i$ tend to infinity and $k_i/\ell_i$ tends to
$u/\gamma\in(0,1)$.  Taking $\ell_1$ sufficiently large for each
sign proves the assertion.
\end{PROOF}

Fix an irrational $\alpha\in(0,1)$ and take $F$ as in
Lemma~\ref{minimal-negative-gadget}, with $A=\{r,z\}$ and
$0<\gamma<\min\{\alpha,1-\alpha\}$.  Put
\[
\begin{gathered}
 d=\left\lfloor\frac{1-\alpha}{\gamma}\right\rfloor,
 \qquad u=1-\alpha-d\gamma,\\
 \beta_j=1-(d+j)\gamma\qquad(j\in\{0,1\}).
\end{gathered}
\]
Write $q=(1-\alpha)/\gamma>0$. The identity
$\gamma=\alpha e_F(|F|)-(\|F\|-2)$ gives
$\alpha(1+q e_F(|F|))=1+q(\|F\|-2)$. Since the coefficient of
$\alpha$ is positive, a rational $q$ would make $\alpha$ rational.  Hence
$0<u<\gamma$, $\beta_0=\alpha+u$, and
$\beta_1=\alpha+u-\gamma>0$.

We use copies of $F$ to define the vertex classes. Fix a finite
index set $\mathcal C$. For each $C\in\mathcal C$, choose a number
$j(C)\in\{0,1\}$, called its kind, and a parameter $z_C$. Take
these parameters distinct and let $Z$ be their set. Write
$\bar z=\langle z_C:C\in\mathcal C\rangle$. Let $B_C(x;\bar z)$
say that $x\notin Z$ and that there is an induced embedding of
$F$ taking $(r,z)$ to $(x,z_C)$ and all other vertices outside
$Z$. We call the images of these other vertices the auxiliary
vertices. Put $B(x;\bar z)=\bigvee_C B_C(x;\bar z)$.
The formula $C(x;\bar z)$ imposes the following two conditions. Here $d\geq1$
because $\gamma<1-\alpha$.
\begin{enumerate}
\item $B_D(x;\bar z)$ fails for every $D\ne C$;
\item there are $d+j(C)$ copies witnessing $B_C(x;\bar z)$ whose
auxiliary sets are pairwise disjoint, and every auxiliary vertex $y$
satisfies $\neg B(y;\bar z)$.
\end{enumerate}
These are first-order formulas defining pairwise disjoint classes.
For a vertex $v$ of specified class $C$, put $\beta_v=\beta_{j(C)}$.

\begin{lemma}
\label{class-path-count}
Let $G_n=G_{n,p_n}$ with
$c_0n^{-\alpha}\leq p_n\leq C_0n^{-\alpha}$, for fixed
$0<c_0\leq C_0<\infty$. Fix $K\geq1$ and let $L\geq1$. Fix the
images of the parameters in a set $W$ with $|W|\leq KL$, and
condition on the induced graph on $W$. Consider a simple path or
cycle with at most $KL$ vertices of specified classes. Some vertices
have prescribed images in $W$, and the others must lie outside $W$.
Assume the $e$ required undirected edges are distinct and each has
an endpoint outside $W$.  Its conditional expected number of realizations is
at most
\begin{equation}
\label{class-path-estimate}
 \exp\bigl(O(L\log(L+1))\bigr)
       n^{\sum_{v\text{ outside }W}\beta_v-\alpha e}.
\end{equation}
The implied constant may depend on $K$, the fixed graph and class
data, and $c_0,C_0$. It is uniform in $n,L$, the locations of the
prescribed vertices, and the induced graph on $W$.
\end{lemma}

\begin{PROOF}{\ref{class-path-count}}
First choose the path or cycle vertices outside $W$ and require
the $e$ edges. We bound the number of realizations by counting
witnesses to class membership at each new vertex. Every path or
cycle vertex satisfies $B$, so none can be auxiliary in a witness.
We retain this restriction and the disjointness of the auxiliary
sets at each root. For an upper bound we may drop all remaining
requirements on a witness except the presence of its edges.

For each successive witness let $S$ be the preimage in $F$ of the
already chosen vertices, including $W$, all path or cycle vertices,
and the preceding witnesses.  There are
$O((L+1)^{\|F\|})$ overlap maps, and $S$ contains both roots.
If $S\subsetneq|F|$, the cost of choosing the remaining vertices
and requiring the edges incident with them is at most
\[
 C_F n^{\delta_F(|F|)-\delta_F(S)}\leq C_F n^{-\gamma},
\]
where $C_F$ is a fixed positive constant, by
Lemma~\ref{minimal-negative-gadget}.  If $S=|F|$, some edge
from the new root to an auxiliary vertex has not yet been required.
Indeed, earlier witnesses at that root have disjoint auxiliary sets,
and no other witness uses a path or cycle vertex as an auxiliary
vertex.  This edge is outside $W$ and differs from the required
path or cycle edges.  Its cost is at most
$C_0n^{-\alpha}\leq C_0n^{-\gamma}$.  In each case only
unexposed edge variables are counted.

For each new vertex in class $C$, its choice gives at most $n$
possibilities and its $d+j(C)$ witnesses each give an edge and
vertex factor bounded by a constant times $n^{-\gamma}$ for a
fixed overlap. The resulting exponent of $n$ is
$1-(d+j(C))\gamma=\beta_{j(C)}$. The $e$ required path or cycle
edges give a further factor of at most $C_0^e n^{-\alpha e}$.
There are $O(L)$ witnesses, so the constants and the choices of
overlap maps together contribute $\exp(O(L\log(L+1)))$.
Multiplying these bounds gives \eqref{class-path-estimate}.
\end{PROOF}

\begin{lemma}
\label{long-pair-path}
Assume $\alpha\in(0,1)$ is quadratic irrational.  There are
first-order formulas $T(\bar x,\bar y;\bar z)$, for pairs
$\bar x,\bar y$, and $V_i(x;\bar z)$, for $i=1,2$, such that
for distinct parameters the sets $V_1,V_2$ are disjoint and $T$ is
a step relation on $V_1\times V_2$. Let $L=L(n)$ be a sequence of
positive integers with $L^2\log(L+1)=o(\log n)$ and let
$G_n=G_{n,p_n}$ with $p_n\asymp n^{-\alpha}$. With high probability
there are parameters and endpoints for which the unique shortest
$T$-path visits at least $L+1$ distinct first coordinates.
The same formulas work uniformly for
$c_0n^{-\alpha}\leq p_n\leq C_0n^{-\alpha}$ with fixed
$0<c_0\leq C_0<\infty$.
\end{lemma}

\begin{PROOF}{\ref{long-pair-path}}
We construct two directed step relations, one for each coordinate,
and arrange that the total weights of their projected walks satisfy
\eqref{opposite-weights} after each complete traversal. Take $u,\gamma$
as above. Since $u/\gamma=(1-\alpha)/\gamma-d$ is irrational,
$u,\gamma$ form a basis of $\bbQ(\alpha)$ over $\bbQ$. Take $\lambda$
from Lemma~\ref{quadratic-balanced-weights}. Put $c=-(\gamma+u)/2$
and $J=[c,c+\gamma)$. Both $0$ and $-u$ are interior points of $J$.
Choose $\eta>0$ small enough that $h$ and $h-u$ lie in the interior
of $J$ whenever $|h|\leq\max\{1,\lambda\}\eta$. For this $\eta$
take the integers $\ell_i^s,k_i^s$ and weights $w_i^s$ given by
that lemma.

For $i=1,2$ use classes $P_{i,h}$ of kind $0$, for
$h\in\bbZ/3\bbZ$.  For each $i,h,s$ use lists of
$\ell_i^s+1$ classes with first class $P_{i,h}$, last class
$P_{i,h+1}$, and $k_i^s$ intermediate positions of kind $1$.
For each placement of these positions choose a list, with distinct
classes at all intermediate positions across all lists.  The other
intermediate positions have kind $0$.  Let $V_i$ be the union
of the classes indexed by $i$, and let $D_i$ allow a step along a graph edge
from one class to the next in one of its lists.  The relations
$D_i$ have no loops or oppositely directed pairs of steps.
Give a step ending at $v$ the weight $\beta_v-\alpha$. The total
weight along a list with indices $i,h,s$ is then $w_i^s$.

With $\bar z$ suppressed, write
$R_{C,D}(x,y)=C(x)\wedge D(y)\wedge E(x,y)$.  On
$V_1\times V_2$ let $T$ be the disjunction, over lists
$(C_0,\ldots,C_a)$ and $(C'_0,\ldots,C'_b)$ for $i=1,2$
with the same $h,s$, of
\[
\begin{aligned}
 &\left(P_{2,h}(y)\wedge y=y'\wedge
             \bigvee_{j<a-1}R_{C_j,C_{j+1}}(x,x')\right)\\
 &\quad\vee\left(R_{C_{a-1},C_a}(x,x')\wedge
                         R_{C'_0,C'_1}(y,y')\right)\\
 &\quad\vee\left(P_{1,h+1}(x)\wedge x=x'\wedge
             \bigvee_{1\leq j<b}R_{C'_j,C'_{j+1}}(y,y')\right).
\end{aligned}
\]
Call a state in $P_{1,h}\times P_{2,h}$ a \emph{main state}.
Starting there, the first coordinate follows its list while the
second stays fixed. On the last step of the first list the second
coordinate takes the first step of a list with the same $h,s$.
It then follows that list to the next main state while the first
coordinate stays fixed. Since the intermediate classes of distinct
lists are disjoint, every walk between main states splits into
traversals of this form. Delete the stationary steps in each
projection and write $W_i$ for the weight of the resulting $D_i$-walk.
Adding \eqref{opposite-weights} over the traversals gives
\begin{equation}
\label{paired-path-weights}
 W_2=-\lambda W_1.
\end{equation}
The lists and formulas are fixed once $\alpha$ is fixed.

For each $L$, specify $L$ successive traversals from phase $h=0$,
starting with running weights $0$.  At a main state take $s=+$
if the first running weight is nonpositive, and $s=-$ otherwise.
At all main states the first weight lies in $[w_1^-,w_1^+]$
and the second is its $-\lambda$ multiple.  Within each
traversal, in each coordinate choose increments $u$ or
$u-\gamma$ to keep the running weight in $J$.  There is exactly
one choice at each step, since the two increments differ by the
length of $J$.  After $\ell_i^s$ steps the weight is congruent
modulo $\gamma$ to its initial value plus $w_i^s$, which lies
in $J$, so it equals that value.  The final increment is $u$,
because the final weight minus $u$ is in $J$.  Exactly $k_i^s$
increments are $u-\gamma$, all at intermediate positions.  Thus
these choices specify one of the available lists.

Let $H_n$ consist of two disjoint paths spelling these lists,
with distinct vertices in each path, and the independent set
$Z$ of parameters.  At each path vertex $v$ of class $C$,
attach $d+j(C)$ copies of $F$ over $(v,z_C)$ with fresh
auxiliary vertices, adding no other edges.  Write $h_v$ for
the running weight at $v$.  If $v$ has kind $1$, then
$h_v<c+u$, by the increment $u-\gamma$ into $v$; if it has
kind $0$, then $h_v<c+\gamma$.  In either case
$h_v-\beta_v<c-(\alpha-\gamma)$.  Since $h_v\geq c$,
for any $v,t$ of the same specified path,
\begin{equation}
\label{interval-weight-bound}
 \beta_t+h_v-h_t>\alpha-\gamma.
\end{equation}
Fix a constant $K$ such that the specified $T$-path has length at
most $KL$. The graph $H_n$ has $O(L)$ vertices and edges. Fix the
images of the parameters in $Z$ and condition on their forming an
independent set, an event of probability $1-o(1)$. We prove four
estimates. The first two give a copy of the specified paths with the
intended vertex classes. The last two control competing walks.

\medskip\noindent
$(*)_1$ For some $\rho>0$ independent of $n$,
\[
 \delta_{H_n}(S\cup Z)-\delta_{H_n}(Z)\geq\rho
 \quad(\varnothing\ne S\subseteq|H_n|\setminus Z).
\]
Consider an attached copy of $F$. By \eqref{negative-gadget-dimension},
a proper subset contributes nonnegatively over its retained roots,
and the full copy contributes $-\gamma$. Thus each retained path
vertex contributes at least $\beta_v$ after its attachments are
counted. Subtracting the costs of the retained path edges, an interval
from $t$ to $v$ contributes at least
$\beta_t+h_v-h_t>\alpha-\gamma$ by \eqref{interval-weight-bound}.
If no path vertex is retained, some attachment has a retained
auxiliary vertex. Its contribution over its retained roots is
nonnegative, and is strictly positive by irrationality of $\alpha$.
There are only finitely many subsets of $|F|$, so the positive
contributions have a uniform positive lower bound. This proves
$(*)_1$. For the number $X$ of induced embeddings of $H_n$ over
$Z$, Lemma~\ref{growing-pattern-counts}(1) now gives
$\operatorname{Var}(X)=o((\mathbb EX)^2)$.

\medskip\noindent
$(*)_2$ Conditional on a fixed induced embedding of $H_n$ over
$Z$, with probability $1-o(1)$ the path vertices realize their
specified classes and the auxiliary vertices satisfy $\neg B$.

Let $W$ be the image of this embedding.  For $y\in W\setminus Z$,
an additional witness to $B_C(y;\bar z)$ using a vertex outside
$W$ has a proper overlap $S$ in $F$ containing both roots.
For each overlap map its expected number is at most
$C_F n^{\delta_F(|F|)-\delta_F(S)}\leq C_F n^{-\gamma}$,
where $C_F$ is a fixed constant.  There are
$O((L+1)^{\|F\|})$ such maps for each $y,C$, so the
probability of any such witness is $o(1)$.

It remains to consider a witness lying entirely in $W$. Off $Z$ it
contains an induced copy of $F-z$, which is $2$-connected. Each
attachment off $Z$ meets the rest of the graph only at its path
vertex. Hence the copy must lie in one attachment or in a specified
path. The latter is impossible since $F-z$ has a vertex of degree
at least three. In an attachment the copy uses all vertices off $Z$.
Its unique vertex of maximum degree is the image of $r$, so $y$
is the path vertex. The image of $z$ is also determined, since $z$
has a neighbor among the auxiliary vertices. Thus the witnesses in
$W$ use precisely the specified roots and parameters. Together with
the preceding estimate this gives $(*)_2$.

\medskip\noindent
$(*)_3$ With probability $1-o(1)$, every simple directed cycle
of length at most $K L$ in $D_1$ or $D_2$ has positive weight.

Such a cycle uses distinct undirected edges, because $D_i$
has no loops or opposite steps.  Its weight is $a-b\alpha$
with integers $a,b$ of size $O(L)$ and $a>0$, since
$\gamma=\alpha e_F(|F|)-(\|F\|-2)$ and every vertex
contributes $\beta_v-\alpha$.  Thus this weight is nonzero.
If $A_2X^2+A_1X+A_0$ is an integral minimal polynomial of
$\alpha$, then
\[
 A_2(a-b\alpha)(a-b\alpha')
   =A_2a^2+A_1ab+A_0b^2
\]
is a nonzero integer.  Since $|a-b\alpha'|=O(L)$, every
negative cycle weight is at most $-\kappa/L$ for a fixed
$\kappa>0$.  Apply Lemma~\ref{class-path-count} with $W=Z$
and sum over lengths and class sequences.  The probability
of a negative cycle is at most
\[
 \exp\bigl(O(L\log(L+1))\bigr)n^{-\kappa/L}=o(1),
\]
using $L^2\log(L+1)=o(\log n)$.

\medskip\noindent
$(*)_4$ Put $\epsilon=(\alpha-\gamma)/2$.  Conditional on the
fixed embedding with image $W$, with probability $1-o(1)$
every simple $D_i$-path of length at most $K L$ between distinct
vertices $v,t$ of the $i$th specified path, whose interior is
nonempty and entirely outside $W$, has weight greater than
$\beta_t-\epsilon$.

For a path of weight $w$, the exponent in
\eqref{class-path-estimate} is $w-\beta_t$, because the
endpoints are fixed.  Summing over endpoints, lengths and
class sequences, the probability of a path with
$w\leq\beta_t-\epsilon$ is at most
\[
 \exp\bigl(O(L\log(L+1))\bigr)n^{-\epsilon}=o(1).
\]
We now work under the conditioning on $Z$ alone. The bounds in
$(*)_2$ and $(*)_4$, each conditional on a specified embedding,
are uniform in the choice of that embedding. Hence the expected number of embeddings for which either
condition fails is $o(\mathbb EX)$. By $(*)_1$ and Chebyshev's
inequality, $X\geq\mathbb EX/2$ with high probability. By Markov's
inequality the number of failing embeddings is less than
$\mathbb EX/2$ with high probability. Thus with probability $1-o(1)$
there is an embedding satisfying both conditions. Estimate $(*)_3$
holds with probability $1-o(1)$ in the same space. The intersection
of these events therefore also has probability $1-o(1)$.

Take the specified $T$-path in this embedding.  A competing
$T$-walk of at most its length projects, after stationary steps
are omitted, to two walks of length at most $K L$.  Delete
simple cycles from these projections to obtain simple paths.
Each deletion strictly reduces weight by $(*)_3$. This uses the
weight of the original projection before deletion when we apply
\eqref{paired-path-weights} below. Between
consecutive visits $v,t$ of such a path to the specified path,
a step inside $W$ is a forward edge of the specified path,
with weight $h_t-h_v$.  Indeed, the embedding is induced, so there is no additional edge
between two vertices of the same specified path. In the remaining
case the segment has a nonempty interior, all outside $W$. By
$(*)_2$ the only vertices of $D_i$ in $W$ lie on the $i$th
specified path.  By $(*)_4$ and
\eqref{interval-weight-bound}, its weight exceeds
\[
 \beta_t-\epsilon>h_t-h_v.
\]
On summing over successive visits, the weight of each projection is
at least the weight of the specified path in that coordinate. The
inequality is strict if an excursion outside $W$ occurs or if we
deleted a cycle. In the remaining case the projection follows the
specified path throughout. Both pairs of weights satisfy
\eqref{paired-path-weights}. Since $\lambda>0$, a strict increase
in either coordinate would force a decrease in the other. Thus both
projections follow the specified paths. Their lists determine each
step in the product, so the specified walk is uniquely shortest.
Its $L+1$ main states have distinct first coordinates. Removing the
conditioning on $Z$ gives the assertion.
All estimates are uniform in $p_n$ in the stated range:
the graph $H_n$ and each counted path or cycle require
$O(L)$ edges, so replacing $n^{-\alpha}$ by $p_n$ changes
edge factors by at most $\exp(O(L))$.  The shared-nonedge
factors remain $1+o(1)$.  These changes are absorbed in
Lemma~\ref{growing-pattern-counts} and
\eqref{class-path-estimate}, including the cycle bound
$\exp(O(L\log(L+1)))n^{-\kappa/L}=o(1)$.
\end{PROOF}

For a definable step relation $S$ on pairs, write
\[
 U_S(\bar u,\bar v):=
 (Q^{\pth}_2\bar x,\bar y)[S(\bar x,\bar y),\bot,\bar u,\bar v],
\]
where $\bot$ is contradictory.  This tests for a unique shortest
$S$-path, by Definition~\ref{e2}.

\begin{lemma}
\label{separated-pair-path-order}
Let $T$ be a step relation on $V_1\times V_2$, where $V_1,V_2$
are disjoint and all three are defined by
$\bbL(Q^{\pth}_2)$-formulas.  Suppose two distinct parameter
vertices outside $V_1\cup V_2$ are available.  If
$U_T(\bar a,\bar b)$ holds for endpoints in $V_1\times V_2$,
then the first-coordinate range of the selected path carries a
linear order $N_{\bar a,\bar b}$ definable uniformly in
$\bbL(Q^{\pth}_2)$.
\end{lemma}

\begin{PROOF}{\ref{separated-pair-path-order}}
We first give a length comparison using only pairs. Let $S_1,S_2$
be step relations on $V_1\times V_2$, each with a unique shortest
path between its given endpoints.
Use $S_1$ on $V_1\times V_2$ and $S_2$, with coordinates
exchanged, on $V_2\times V_1$.  These sets of states are
disjoint.  Use diagonal pairs of the two parameter vertices
as a common source and sink.  Add a step from the source to
each initial state and from each terminal state to the sink,
exchanging coordinates in the second copy.  At a terminal
state allow only the step to the sink; the sink has no
successor.  Every source-to-sink walk stays in one copy
until it reaches the sink.  In each copy its shortest length
is two more than the corresponding original length, and
that shortest walk is unique.  Thus, under the two original
uniqueness tests, the negation of the source-to-sink $U$-test
expresses equality of the original lengths.  This also works
when either original path has length zero.

We use this comparison to test whether $\bar s$ occurs on the
selected path from $\bar a$ to $\bar b$. The endpoints belong to
the path. For any other $\bar s$, remove all steps incident with
$\bar s$. If it was outside the path, the original unique shortest
walk survives. Conversely, if the modified relation has a unique
shortest walk of the original length, that walk is also shortest
in $T$. By uniqueness it is the original walk, which therefore
avoids $\bar s$. The length comparison above expresses this test.

For $\bar t$ on the path, the prefix ending at $\bar t$ is also
uniquely shortest. Indeed, another walk of the same or smaller
length could be followed by the original suffix. Thus a distinct
state $\bar s$ precedes $\bar t$ exactly when it belongs to this
prefix. Finally, a first coordinate may occur more than once. Assign
to each such vertex the first state, in the order just defined, at
which it occurs. The order on these states induces the required
strict linear order on the first coordinates. Its domain and
successor are uniformly definable. Lemmas~\ref{arity}(1)
and~\ref{arith-order} give truncated arithmetic on this order.
\end{PROOF}

\begin{lemma}
\label{large-orders-oscillation}
Let $M_n$ be random finite structures with universe $[n]$.
Suppose fixed $\bbL(Q^{\pth}_2)$-formulas define a nonempty
linearly ordered set of vertices $N_{\bar c}$ for every
parameter tuple satisfying a fixed
$\bbL(Q^{\pth}_2)$-formula $\chi(\bar c)$. Suppose that with high
probability there is such a tuple with
\[
 \|N_{\bar c}\|\geq1+\lceil\log\log n\rceil.
\]
Then there is a sentence $\sigma\in\bbL(Q^{\pth}_2)$ with
\[
 \liminf_{n\to\infty}\Prob(M_n\models\sigma)=0,
 \qquad
 \limsup_{n\to\infty}\Prob(M_n\models\sigma)=1.
\]
Here $\log$ denotes the natural logarithm.
\end{lemma}

\begin{PROOF}{\ref{large-orders-oscillation}}
Let $\bar c_1,\bar c_2$ satisfy $\chi$. To compare the sizes of
their orders, start with the pair of least elements and take a
successor in each coordinate at every step. The resulting relation
is a partial function. Its reachable pairs consist precisely of
elements of the same rank, and each is reached by a unique shortest
path. Thus the last element of $N_{\bar c_1}$ occurs as a first
coordinate of a reachable pair if and only if
$\|N_{\bar c_1}\|\leq\|N_{\bar c_2}\|$. Quantifying over the
second tuple defines the tuples whose orders have largest size.

Let $r$ be the last rank of a largest order.  By
Lemmas~\ref{arith-order} and~\ref{arity}(1), the partial
function on pairs taking successor in the first coordinate
and doubling the second is uniformly definable on ranks
$0,\ldots,r$.  Its unique shortest path test from $(0,1)$
to $(x,y)$ defines $y=2^x$ for values in the domain.
Threefold composition defines
\[
 f(x)=2^{2^{2^x}}\qquad\text{when }f(x)\leq r.
\]
Suppose the order contains rank $4$. Starting at $4$, iterate $f$
as long as its value belongs to the order. The last element of this
orbit is the unique one reachable from $4$ which has no $f$-successor.
It has even index, counting $4$ as index zero, exactly when it is
reachable from $4$ under $f\circ f$. Both tests are definable, since
every reachable pair for a partial function has a unique shortest
walk and we can represent a unary state by a diagonal pair.

Let $\sigma$ assert the existence of a tuple defining a
largest order which contains rank $4$ and satisfies this
last test.  In $\bbN$, put
\[
 t_0=4,\qquad t_{j+1}=2^{2^{2^{t_j}}},
 \qquad n_j=2^{2^{3t_j}}.
\]
For $t_j\geq4$ we have $3t_j<2^{t_j}$ and hence
$n_j<t_{j+1}$.  Also
\[
 \log\log n_j=3t_j\log2+\log\log2>t_j.
\]
With probability $1-o(1)$, a largest order in $M_{n_j}$
therefore has last rank satisfying
\[
 t_j\leq r<n_j<t_{j+1}.
\]
All largest orders then have $t_j$ as the last rank
reachable from $4$ under $f$.  Thus
$\Prob(M_{n_j}\models\sigma)$ tends to $1$ along even $j$
and to $0$ along odd $j$.
\end{PROOF}

\begin{PROOF}[Proof of Theorem~\ref{quadratic-failure}.]{\ref{quadratic-failure}}
For all sufficiently large $n$, put $L=\lceil\log\log n\rceil$.
Then $L^2\log(L+1)=o(\log n)$, so Lemma~\ref{long-pair-path}
applies. For its relation $T$, let $\chi(\bar z,\bar a,\bar b)$
say that the parameters are distinct, both endpoints lie in
$V_1\times V_2$, and $U_T(\bar a,\bar b)$ holds. Every parameter
lies outside $V_1\cup V_2$, so we can use two of them in
Lemma~\ref{separated-pair-path-order}. This gives a definable order
for every tuple satisfying $\chi$. By Lemma~\ref{long-pair-path},
with high probability one of these orders has size at least $L+1$.
The conclusion now follows from Lemma~\ref{large-orders-oscillation}.
\end{PROOF}

\begin{theorem}[Failure for a family of type (B) models]
\label{B-effective-exponent-failure}
Let $G_n=G_{n;\bar\alpha}$ be the random structures of
type~\emph{(B)} from Definition~\ref{random-models-AB}.
Suppose that, for some fixed integer $k\geq0$ with
$k\alpha_1<\alpha_2$, the real number
$
 \theta=\frac{1-\alpha_2}{1-k\alpha_1}
$
is quadratic irrational.  Then there is a sentence
$\sigma\in\bbL(Q^{\pth}_2)(\{R_1,R_2\})$ such that
\[
 \liminf_{n\to\infty}\Prob(G_n\models\sigma)=0,
 \qquad
 \limsup_{n\to\infty}\Prob(G_n\models\sigma)=1.
\]
In particular this conclusion holds for every admissible type~\emph{(B)}
pair with quadratic irrational $\alpha_2$, by taking $k=0$.
In that case the witnessing sentence can use only $R_2$.
\end{theorem}

\begin{PROOF}{\ref{B-effective-exponent-failure}}
We first define the vertex set on which to interpret the sparse
graph. Put $\beta=1-k\alpha_1$ and $a_k=1/k!$. By hypothesis
$0<1-\alpha_2<\beta\leq1$, so $0<\theta<1$. Let $D_k(x)$ be the
first-order formula saying that $x$ has at least $k$ distinct
$R_1$-successors. For $k=0$ use $D_0(x)=(x=x)$. Write
$D_n=D_k(G_n)$ and $N_n=|D_n|$.

For $k\geq1$, the events $D_k(v)$ for $v\in[n]$ are independent,
since each depends only on ordered $R_1$-edges with initial vertex
$v$. Their common probability is
\[
\begin{split}
 \pi_n
 &=\Prob\bigl(\operatorname{Bin}(n-1,n^{-1-\alpha_1})\geq k\bigr)\\
 &\sim\frac{n^{-k\alpha_1}}{k!}.
\end{split}
\]
To see the asymptotic equivalence, let $Y$ denote the binomial
variable in this display. The lower bound $\Prob(Y=k)$ and the
upper bound $\mathbb E\binom{Y}{k}$ are both asymptotic to
$n^{-k\alpha_1}/k!$, since $(n-1)n^{-1-\alpha_1}\to0$.
Thus $N_n$ has distribution $\operatorname{Bin}(n,\pi_n)$ with
mean asymptotic to $a_kn^\beta\to\infty$. Chernoff's inequality gives
\begin{equation}
\label{B-selected-domain-size}
 \frac{N_n}{a_k n^\beta}\longrightarrow1
 \quad\text{in probability}.
\end{equation}
For $k=0$ the same assertion holds with $N_n=n$.

On $D_n$ interpret an undirected graph by
\[
 E_k(x,y):=D_k(x)\wedge D_k(y)\wedge x\ne y
             \wedge\bigl(R_2(x,y)\vee R_2(y,x)\bigr).
\]
Conditional on the entire $R_1$-structure, its edges on
distinct unordered pairs are independent, each with probability
\[
 q_n=2n^{-(1-\alpha_2)}-n^{-2(1-\alpha_2)}.
\]
Thus the interpreted graph is exactly $G_{N_n,q_n}$, up to
the naming of its vertices.  By
\eqref{B-selected-domain-size} and $\beta\theta=1-\alpha_2$,
\[
 q_n N_n^\theta\longrightarrow 2a_k^\theta
 \quad\text{in probability}.
\]
On an $R_1$-measurable event of probability $1-o(1)$,
therefore, $N_n$ lies between two fixed positive multiples
of $n^\beta$, and
$q_n$ lies between two fixed positive multiples of
$N_n^{-\theta}$.

Apply the uniform version of Lemma~\ref{long-pair-path},
with exponent $\theta$ and
$L(m)=\lceil2\log\log m\rceil$ for large $m$, to this
conditional graph. Indeed, on the preceding event $N_n\geq cn^\beta$
for a fixed $c>0$ and $q_nN_n^\theta$ lies in a fixed compact
subinterval of $(0,\infty)$. The supremum of the failure probabilities
in Lemma~\ref{long-pair-path} over these sizes and edge probabilities
therefore tends to zero.  Together with
Lemma~\ref{separated-pair-path-order}, it gives fixed
$\bbL(Q^{\pth}_2)$-formulas defining nonempty linear orders
on subsets of $D_n$, one of size at least $1+L(N_n)$ with
probability $1-o(1)$.

We translate these formulas into the vocabulary $\{R_1,R_2\}$ by
induction. Replace adjacency by $E_k$ and relativize first-order
quantifiers to $D_k$. For a path quantifier of arity $j\leq2$,
require both endpoints to lie in $D_k^j$ and restrict both tuples
of each step formula to $D_k^j$. Thus at every state the search for
a first-priority successor ranges over exactly the interpreted
domain. All admissible walks, with their lengths and multiplicities,
are preserved. The translation therefore uses path quantifiers of
arity at most two. Include these domain restrictions also in the
parameter condition and in the formula defining the ordered set.
Then every tuple satisfying the condition defines a nonempty order,
whether or not the probabilistic size estimate holds.

Uniformly for $N_n$ between fixed positive multiples of
$n^\beta$,
\[
 \log\log N_n=\log\log n+\log\beta+o(1).
\]
It follows that $L(N_n)\geq\lceil\log\log n\rceil$ for
all sufficiently large $n$ on that event.  Thus the
translated formulas, in structures with the original
universe $[n]$, satisfy the hypothesis of
Lemma~\ref{large-orders-oscillation}.  That lemma gives a
single sentence with the asserted lower and upper limits.
\end{PROOF}

\begin{example}
\label{B-explicit-counterexamples}
We give two choices of admissible parameters illustrating the cases
$k=0$ and $k=1$ of Theorem~\ref{B-effective-exponent-failure}.
\begin{enumerate}
\item Take
$
 \alpha_1=\frac{\sqrt2}{100},$ and $
 \alpha_2=\frac{\sqrt3}{10}.
$
Then $0<\alpha_1<\alpha_2<1/4$, and
$1,\alpha_1,\alpha_2$ are linearly independent over
$\bbQ$.  With $k=0$, the effective exponent is
$1-\sqrt3/10$, which is quadratic irrational.
\item Take
$
 \alpha_1=\frac{\sqrt2}{100}, $ and $
 \alpha_2=1-\frac{\sqrt3}{2}+\frac{\sqrt6}{200}.
$
Here again $0<\alpha_1<\alpha_2<1/4$.  Independence of
$1,\sqrt2,\sqrt3,\sqrt6$ over $\bbQ$ gives the required
independence of $1,\alpha_1,\alpha_2$.  For $k=1$,
$
 \frac{1-\alpha_2}{1-\alpha_1}=\frac{\sqrt3}{2},
$
so the theorem applies to this pair as well.
\end{enumerate}
\end{example}

\noindent\textbf{Use of AI.}
The authors wrote the manuscript and developed the main ideas of the proofs. During the revision, ChatGPT was used to proofread the text and identify gaps in the arguments. It also helped complete the count of overlapping paths in the proof of Observation~\ref{random-model-B-critical} and clarify the conditioning argument in the proof of Lemma~\ref{long-pair-path}. Theorem \ref{B-effective-exponent-failure} was also obtained by the help of AI. The authors take full responsibility for the content.

\end{document}